\documentclass[pdflatex,sn-mathphys-num]{sn-jnl}
\pdfoutput=1
\usepackage{amsmath,amssymb,amsfonts,amsthm}
\usepackage{graphicx,booktabs,tabularx,array}
\usepackage{enumitem}
\usepackage{needspace}
\usepackage{url}
\usepackage{xcolor}
\usepackage{colortbl,tabularray}
\SetTblrTracing{none}
\usepackage[figuresright]{rotating}
\usepackage{fix-cm}
\usepackage[ruled,vlined,noline]{algorithm2e}
\theoremstyle{thmstyleone}
\newtheorem{theorem}{Theorem}[section]
\newtheorem{proposition}[theorem]{Proposition}
\newtheorem{corollary}[theorem]{Corollary}
\newtheorem{lemma}[theorem]{Lemma}
\theoremstyle{thmstyletwo}
\newtheorem{remark}{Remark}[section]

\newcommand{\Hh}{\mathcal H}
\newcommand{\Rr}{\mathbb R}
\newcommand{\E}{\mathcal E}
\newcommand{\Eh}{\widehat{\mathcal E}}

\DeclareMathOperator*{\argmin}{argmin}
\AtBeginDocument{\hypersetup{hidelinks,allcolors=black}\color{black}}

\begin{document}
\title[Strong convergence without an eventual ball condition]{Strong Convergence without an Eventual Ball Condition: Inertial Tikhonov Dynamics and a~Proximal-Gradient Algorithm}
\author[1]{\fnm{Hong-lu} \sur{Li}}\email{{\color{black}\href{mailto:lihonglu_7988@163.com}{lihonglu\_7988@163.com}}}
\author[2]{\fnm{Xin} \sur{He}}\email{{\color{black}hexinuser@163.com}}
\author*[1]{\fnm{Yi-bin} \sur{Xiao}}\email{{\color{black}xiaoyb9999@hotmail.com}}
\affil[1]{\orgdiv{School of Mathematical Sciences},
\orgname{University of Electronic Science and Technology of China},
\orgaddress{\city{Chengdu},\postcode{611731},\state{Sichuan},\country{P.R. China}}}
\affil[2]{\orgdiv{School of Science},
\orgname{Xihua University},
\orgaddress{\city{Chengdu},\postcode{610039},\state{Sichuan},\country{P.R. China}}}

\abstract{In this paper, we study an inertial gradient dynamical system with
damping $\alpha/t^q$ ($q\in[0,1]$) and Tikhonov regularization $c/t^p$ for minimizing a convex
function $f$ in a real Hilbert space.
Using a new energy function and the projection property of the
minimum-norm solution $x^*$, we prove directly that every trajectory converges
strongly to $x^*$ without an eventual ball condition and satisfies
$f(x(t))-\min f=o(t^{-p})$. For every $c>0$, these conclusions hold when
$0\le q<1$, $0<p\le q+1$, and $\alpha>0$, as well as when $q=1$,
$0<p<2$, and $\alpha\ge3$.
On the critical line $p=q+1$ with $0<q<1$, this result
settles the question of trajectory convergence left open by L\'aszl\'o
(\emph{J. Differential Equations}, 2023) and sharpens his estimate for
$f(x(t))-\min f$ from $O(t^{-2q})$ to $o(t^{-(q+1)})$.
At the endpoint $q=1$, $p=2$, we likewise obtain strong convergence
for every $\alpha>3$ and $c>0$. This answers, for $\alpha>3$, the critical strong-convergence
\textbf{open question} stated by Attouch, Balhag, Chbani, and Riahi
(\emph{J. Differential Equations}, 2022) and by Attouch and L\'aszl\'o
(\emph{Math. Methods Oper. Res.}, 2024), without an eventual ball condition,
even in infinite-dimensional Hilbert spaces. At this endpoint, $f(x(t))-\min f=o(t^{-2})$ for $\alpha>3$,
with a logarithmic correction when $\alpha=3$.
We also derive a proximal-gradient algorithm for a composite objective
$F=f+g$, where $g$ is proper, lower semicontinuous, and convex.
For the same three ranges of $(q,p,\alpha)$, a discrete energy estimate yields
$\|x_k-P_{\argmin F}(0)\|\to0$ without a ball condition and
$F(x_k)-\min F=o(k^{-p})$.}
\maketitle

\section{Introduction}\label{sec:introduction}
Let $\Hh$ be a real Hilbert space with inner product
$\langle\cdot,\cdot\rangle$ and associated norm $\|\cdot\|$. We consider
the unconstrained convex minimization problem
\begin{equation}\label{eq:problem}
\min_{x\in\Hh} f(x),
\end{equation}
where $f:\Hh\to\Rr$ is convex and continuously Fr\'echet differentiable.
Problems of the form \eqref{eq:problem} arise, for example, in
logistic regression for document classification~\cite{Lin2008},
least-squares estimation~\cite{Hastie2022}, and magnetic source
imaging~\cite{Wang1993}.
For the continuous-time analysis, assume that $S:=\argmin f\ne\varnothing$,
and write $f^*:=\min f$.
When minimizers are not unique, which one should an algorithm return?
Among all minimizers, we seek the unique one of smallest norm,
denoted by $x^*:=P_S(0)$.

\subsection{Related work and motivation}
Nesterov~\cite{Nesterov1983} proposed an accelerated gradient method
with $f(x_k)-f^*=O(k^{-2})$ for smooth convex minimization.
To better understand Nesterov's method, Su et al.~\cite{Su2016}
derived its continuous-time limit and obtained
$f(x(t))-f^*=O(t^{-2})$ for the dynamical system
$\ddot x(t)+\frac{\alpha}{t}\dot x(t)+\nabla f(x(t))=0$
with $\alpha=3$.
Extending this analysis to $\alpha>3$, Attouch et al.~\cite{Attouch2018MP}
established weak convergence of the trajectory to a minimizer in a
real Hilbert space, while May~\cite{May2017} improved the objective
rate to $o(t^{-2})$.
In discrete time, the corresponding question is whether the iterates
converge while retaining the accelerated rate.
For an $L$-Lipschitz continuous gradient, Chambolle and
Dossal~\cite{ChambolleDossal2015} used the inertial coefficient
$(k-1)/(k+\alpha-1)$ to obtain weak convergence of the iterates and
$f(x_k)-f^*=O(k^{-2})$ for $\alpha>3$ and $0<s\le1/L$.
For the same range of $\alpha$ and $0<s<1/L$, Attouch and
Peypouquet~\cite{AttouchPeypouquet2016} sharpened the objective rate to
$o(k^{-2})$ and proved $\|x_k-x_{k-1}\|=o(k^{-1})$.
At the critical value $\alpha=3$, Bo\c{t} et al.~\cite{BotFadiliNguyen2025}
established weak convergence of the iterates to a minimizer.
However, in an infinite-dimensional Hilbert space, weak convergence
alone does not imply convergence in norm. Moreover, convergence to
a minimizer does not ensure selection of the minimum-norm solution $x^*$.
This raises the following question: can one retain fast objective
convergence while ensuring that trajectories and iterates converge
strongly to $x^*$ from arbitrary initial data?

Adding a vanishing Tikhonov term to an inertial dynamical system
can promote convergence to the minimum-norm solution $x^*=P_S(0)$.
For damping $\alpha/t$, Attouch et al.~\cite{Attouch2018JMAA} obtained
the objective rate $O(t^{-2})$ for $\alpha\ge3$, and $o(t^{-2})$ for
$\alpha>3$, under a fast-decay condition on the regularization coefficient.
However, their strong convergence result for the whole trajectory
required an incompatible decay condition and an additional ball condition.
In discrete time, Attouch et al.~\cite{AttouchCabot2018JOTA} likewise
established fast objective convergence and strong ergodic convergence
to $x^*$ under incompatible decay conditions, without establishing
strong convergence of the iterates to $x^*$.

To obtain fast objective convergence and strong convergence to $x^*$
under the same conditions, Attouch et al.~\cite{Attouch2022} considered
$\varepsilon(t)=t^{-p}$ with $0<p<2$.
They obtained $f(x(t))-f^*=O(t^{-p})$ together with strong convergence
to $x^*$, without a ball condition.
Attouch et al.~\cite{Attouch2023AMO} subsequently extended these rate
and strong convergence results to suitable dynamics with Hessian-driven
damping, under their parameter assumptions.
A limitation worth noting is that the damping coefficient $\alpha/t^q$
and the regularization coefficient in the original model are explicitly coupled
through $q=p/2$.
To relax this restriction, L\'aszl\'o~\cite{Laszlo2023} allowed the two
exponents to vary independently and proved strong convergence for
$0<q<1$ and $0<p<q+1$, although his $O(t^{-p})$ estimate covered
only part of this region.
In their multiobjective analysis, Bo\c{t} and Sonntag~\cite{BotSonntag2026}
extended this rate to the whole region in the single-objective case,
under their assumptions.
In discrete time, Karapetyants and L\'aszl\'o~\cite{KarapetyantsLaszlo2024}
used two Tikhonov terms to obtain $O(k^{-p})$ and strong convergence to
$x^*$ without a ball condition for $0<p<2$.
Adly et al.~\cite{Adly2026} established an explicit
gradient counterpart of the coupled continuous result, obtaining
$O(k^{-p})$ and strong convergence to $x^*$ for $0<p<2$.
To accommodate nonsmooth objectives, L\'aszl\'o developed an inertial
proximal algorithm~\cite{Laszlo2025} and a proximal-gradient algorithm
for composite problems~\cite{Laszlo2025Composite}, with objective rates
and minimum-norm strong convergence under their respective parameter
restrictions.
For $0<q<1$, however, these strong convergence results do not cover
$p=q+1$. In addition, at this boundary, the continuous rate $O(t^{-2q})$ in
\cite{Laszlo2023} and the discrete rates with fixed stepsizes in
\cite{Laszlo2025,Laszlo2025Composite} have exponents below $q+1$.
For a comparison of the objective convergence rates, strong convergence
results, discrete algorithms, and associated parameter restrictions and
additional assumptions in the related literature, see
Table~\ref{tab:literature-matrix}.
Notably, L\'aszl\'o~\cite[Introduction, item~3]{Laszlo2023} explicitly left
trajectory convergence at this boundary unresolved.

At the endpoint $q=1$, corresponding to Nesterov damping $\alpha/t$,
Bo\c{t} et al.~\cite{Bot2021} for Hessian-driven dynamics and Alecsa
and L\'aszl\'o~\cite{Alecsa2021} for a perturbed heavy-ball system
established strong convergence to $x^*$ under their respective parameter
assumptions and an eventual ball condition, requiring the trajectory to
eventually stay either in the open ball $B(0,\|x^*\|)$ or in its complement.
For $\varepsilon(t)=c/t^2$ and $\alpha>3$, Attouch and
L\'aszl\'o~\cite{AttouchLaszlo2024} obtained fast objective rates and
$\liminf_{t\to\infty}\|x(t)-x^*\|=0$.
They also established the corresponding liminf conclusion for their
proximal algorithm, while full strong convergence of the trajectory or
iterates was proved under the respective eventual ball condition.
In discrete time, Adly et al.~\cite{Adly2026} obtained objective
convergence rates for $\varepsilon_k=c/k^2$ under their parameter
assumptions, without establishing minimum-norm strong convergence.
Within their finite-dimensional framework for linearly constrained
optimization, Li and Xiao~\cite{LiXiao2026} established strong convergence
without a ball condition in the unconstrained specialization of this
critical regime for $\alpha>3$ and globally Lipschitz continuous $\nabla f$.
Notably, these results leave unresolved, in a general real Hilbert space
with $\nabla f$ Lipschitz continuous on bounded sets, the critical question
explicitly posed in \cite[Introduction, item~(iii)]{Attouch2022} and
\cite[Remark~4]{AttouchLaszlo2024}: whether the whole trajectory converges
strongly to $x^*$ for every $\alpha>3$ and $c>0$ without an eventual
ball condition.

Motivated by these results, we seek conditions on the damping and
regularization under which minimum-norm strong convergence and fast
convergence of the objective values hold simultaneously without an
eventual ball condition. We allow the exponents $q$ and $p$ to vary
independently so as to include both the boundary $p=q+1$ for $0\le q<1$
and the critical choice $q=1$, $p=2$. We also ask whether a proximal-gradient discretization retains these
properties for composite objectives and the same exponents.
To this end, we consider the dynamical system
\begin{equation}\label{eq:system}
\ddot x(t)+\frac{\alpha}{t^q}\dot x(t)
+\nabla f(x(t))+\frac{c}{t^p}x(t)=0,
\qquad t\ge t_0>0,
\end{equation}
where $f:\Hh\to\Rr$ is convex and continuously Fr\'echet differentiable,
$\nabla f$ is Lipschitz continuous on bounded subsets of $\Hh$, and
$S=\argmin f\ne\varnothing$. We take $\alpha,c>0$, $q\in[0,1]$, and $p>0$.
The choice $q=0$ gives constant damping. For $q=1$ and $p=2$, the critical case discussed above
takes the following form:
\begin{equation}\label{eq:critical-model}
\ddot x(t)+\frac{\alpha}{t}\dot x(t)+\nabla f(x(t))+\frac{c}{t^2}x(t)=0.
\end{equation}

\subsection{Main contributions}
The main contributions of this paper are summarized as follows.
\begin{enumerate}[label=\textup{(\roman*)},leftmargin=1.8em]
\item Assume that $\nabla f$ is Lipschitz continuous on bounded subsets
of a general real Hilbert space $\Hh$. For every $c>0$, we prove strong
convergence of every trajectory of \eqref{eq:system} to $x^*$ without
an eventual ball condition, together with
$f(x(t))-f^*=o(t^{-p})$ and $\|\dot x(t)\|=o(t^{-p/2})$.
These results hold for $0\le q<1$, $0<p\le q+1$, and $\alpha>0$,
and for $q=1$ with either $0<p<2$, $\alpha\ge3$, or $p=2$, $\alpha>3$.
Our proof estimates $\|x(t)-x^*\|$ directly, without tracking the
minimizers of the time-dependent regularized objectives.
At $p=q+1$ with $0<q<1$, this resolves the \textbf{open question} of trajectory
convergence in \cite{Laszlo2023} and improves the objective rate from
$O(t^{-2q})$ to $o(t^{-(q+1)})$.
At $q=1$ and $p=2$, it answers, for every $\alpha>3$, the
\textbf{open question} of strong convergence posed in
\cite{Attouch2022,AttouchLaszlo2024}.
For $q=1$, $p=2$, and $\alpha=3$, we also obtain
logarithmically corrected objective and velocity rates.
\item For globally $L$-Lipschitz continuous $\nabla f$, we derive a
proximal-gradient algorithm for $F=f+g$, where $g$ is proper,
lower semicontinuous, and convex and $\argmin F\ne\varnothing$.
For any $0<s\le1/L$, including $s=1/L$, the same three parameter
ranges yield strong convergence to $P_{\argmin F}(0)$ without an
eventual ball condition and the rates $F(x_k)-\min F=o(k^{-p})$
and $\|x_k-x_{k-1}\|=o(k^{-p/2})$.
Each iteration uses one gradient and one proximal evaluation;
when $g=0$, the method is purely explicit.
For $q=1$, $p=2$, and $\alpha=3$, we also obtain the corresponding
logarithmic rates and a subsequence converging strongly to
$P_{\argmin F}(0)$.
\end{enumerate}

A detailed comparison with representative related works is given in
Table~\ref{tab:literature-matrix}.
\begin{sidewaystableorg}[p]\setlength{\belowcaptionskip}{0pt}\centering\color{black}
\caption{Comparison with representative related works: objective convergence rates and strong convergence.}
\label{tab:literature-matrix}
\begingroup\hypersetup{citecolor=black}
\fontsize{8}{8.4}\selectfont
\begin{tblr}{
 width=\linewidth,
 colspec={Q[c,m,wd=51pt]Q[c,m,wd=26pt]Q[c,m,wd=98pt]Q[c,m,wd=62pt]Q[c,m,wd=49pt]Q[c,m,wd=64pt]Q[c,m,wd=86pt]X[c,m]},
 colsep=1pt,rowsep=1pt,vspan=even,
 column{1}={leftsep=0pt},column{8}={rightsep=0pt},
 rows={font=\fontsize{8}{8.4}\selectfont},
 hline{2,3,19}={0.5pt,black},
 hline{5,7,9,11,13,15,17}={0.3pt,black!45},
 hline{4,6,8,10,12,14,16}={2-6}{0.2pt,black!25},
 hline{18}={2-7}{0.2pt,black!25}
}
\SetCell[c=8]{c} {\color{black}\shortstack[c]{Strong: ball-free minimum-norm strong convergence (entire primal trajectory/sequence)\\ In Strong rows: $\checkmark$: established; \textendash: range not covered by the cited results; $\times$: not established for studied cases}} & & & & & & &  \\
{\color{black}References} & {\color{black}Result} & {I\par $0\le q<1$\par $p<q+1$} & {II\par $0\le q<1$\par $p=q+1$} & {III: $q=1$\par $p<2$\par $\alpha\ge3$} & {IV: $q=1$\par $p=2$\par $\alpha>3$} & {\color{black}Discrete algorithm\par and results} & {\color{black}Scope and limitations} \\
\SetCell[r=2]{c,m} {\color{black}\hypersetup{citecolor=black}Alecsa-- L\'aszl\'o\,\cite{Alecsa2021}} & {\color{black}Rate} & {\color{black}\textcolor{black}{\textendash}} & {\color{black}\textcolor{black}{\textendash}} & {\color{black}\textcolor{black}{\textendash}} & {\color{black}\cite{Alecsa2021}: $O(t^{-2})$} & \SetCell[r=2]{c,m} {$\times$} & \SetCell[r=2]{c,m} {\color{black}\hypersetup{citecolor=black} (Continuous results only);\par Strong convergence under an eventual ball condition:\par III: $1<p<2$, $\alpha>3$;\par IV: $c>2\alpha(\alpha-3)/9$} \\
 & {\color{black}Strong} & {\color{black}\textendash} & {\color{black}\textendash} & {\color{black}$\times$} & {\color{black}$\times$} &  &  \\
\SetCell[r=2]{c,m} {\color{black}\hypersetup{citecolor=black}L\'aszl\'o\,\cite{Laszlo2023}\par Bo\c{t}-- Sonntag\,\cite{BotSonntag2026}} & {\color{black}Rate} & {\color{black}\cite{Laszlo2023}:\par \mbox{$O(t^{-p})$ ($p\le\tfrac{4q+2}{3}$)}\par \mbox{$O(t^{2p-4q-2})$ ($p>\tfrac{4q+2}{3}$)}\par \cite{BotSonntag2026}: $O(t^{-p})$\par{\color{black}($q>0$)}} & {\color{black}$O(t^{-2q})$\par{\color{black}($q>0$)}} & {\color{black}$O(t^{-p})$\par{\color{black}\mbox{(\cite{Laszlo2023}: $\alpha>3$)}}} & {\color{black}$O(t^{-2})$} & \SetCell[r=2]{c,m} {\textcolor{black}{$\times$}} & \SetCell[r=2]{c,m} {\color{black}\hypersetup{citecolor=black} (Continuous results only)} \\
 & {\color{black}Strong} & {\color{black}$\checkmark$\par{\color{black}($q>0$)}} & {\color{black}$\times$} & {\color{black}$\times$} & {\color{black}$\times$} &  &  \\
\SetCell[r=2]{c,m} {\color{black}\hypersetup{citecolor=black} Attouch et al. \cite{Attouch2022}\par Attouch-- L\'aszl\'o\,\cite{AttouchLaszlo2024}} & {\color{black}Rate} & {\color{black}\cite{Attouch2022}: $O(t^{-p})$\par\cite{AttouchLaszlo2024}: $O(t^{1-3p/2})$\par{\color{black}($q=p/2$; \cite{AttouchLaszlo2024}: $p>2/3$)}} & {\color{black}\textcolor{black}{\textendash}} & {\color{black}\textcolor{black}{\textendash}} & {\color{black}\cite{AttouchLaszlo2024}: $O(t^{-2})$\par{\color{black}(continuous)}} & \SetCell[r=2]{c,m} {\color{black}\hypersetup{citecolor=black}\cite{AttouchLaszlo2024}: implicit discretization (IV); $o(k^{-2r})$, $1/2\le r<1$} & \SetCell[r=2]{c,m} {\color{black}\hypersetup{citecolor=black} (Discrete results in IV: \cite{AttouchLaszlo2024} only);\par \cite{AttouchLaszlo2024}: strong convergence under an eventual ball condition:\par I: $p>2/3$;\par IV: continuous and discrete;\par \textbf{Open question posed for IV\,\cite{Attouch2022,AttouchLaszlo2024}}} \\
 & {\color{black}Strong} & {\color{black}\cite{Attouch2022}: $\checkmark$; \cite{AttouchLaszlo2024}: $\times$\par{\color{black}($q=p/2$)}} & {\color{black}\textendash} & {\color{black}\textendash} & {\color{black}$\times$} &  &  \\
\SetCell[r=2]{c,m} {\color{black}\hypersetup{citecolor=black}L\'aszl\'o\,\cite{Laszlo2025}} & {\color{black}Rate} & {\color{black}\mbox{$O(k^{-p})$ ($p<\tfrac{4q+2}{3}$)}\par \mbox{$O(k^{2p-4q-2})$ ($p\ge\tfrac{4q+2}{3}$)}\par {\color{black}($q>0$; $p>1$)}} & {\color{black}$o(k^{-2r})$\par{\color{black}(\mbox{$\frac12\!<\!r\!<\!\frac{q+1}{2}$})}} & {\color{black}\textcolor{black}{\textendash}} & {\color{black}$o(k^{-2r})$\par{\color{black}(\mbox{$\frac12\!<\!r\!<\!1$})}} & \SetCell[r=2]{c,m} {\color{black}Implicit proximal method} & \SetCell[r=2]{c,m} {\color{black}\hypersetup{citecolor=black} (Discrete results only);\par $q>0$ (I--II)} \\
 & {\color{black}Strong} & {\color{black}$\checkmark$\par{\color{black}($q>0$; $p>1$)}} & {\color{black}$\times$} & {\color{black}\textendash} & {\color{black}$\times$} &  &  \\
\SetCell[r=2]{c,m} {\color{black}\hypersetup{citecolor=black}L\'aszl\'o\,\cite{Laszlo2025Composite}} & {\color{black}Rate} & {\color{black}$O(k^{-p})$ ($p<2q$)\par $O(k^{-2q})$ ($p\ge2q$)\par{\color{black}($q\ge1/2$)}} & {\color{black}$O(k^{-2q})$\par{\color{black}($q\ge1/2$)}} & {\color{black}\textcolor{black}{\textendash}} & {\color{black}$O(k^{-2})$\par{\color{black}($a<1/2$)}} & \SetCell[r=2]{c,m} {\color{black}Proximal-gradient method with two Tikhonov terms} & \SetCell[r=2]{c,m} {\color{black}\hypersetup{citecolor=black} (Discrete results only);\par Extrapolation exponent $q$;\par $0<a\le1/(2q)$;\par {\bfseries\boldmath $0<s<1/L$;\par $s=1/L$: not covered}} \\
 & {\color{black}Strong} & {\color{black}$\checkmark$\par{\color{black}($q\ge1/2$; $p<2q$)}} & {\color{black}$\times$} & {\color{black}\textendash} & {\color{black}$\times$} &  &  \\
\SetCell[r=2]{c,m} {\color{black}\hypersetup{citecolor=black}Li--Xiao \cite{LiXiao2026}} & {\color{black}Rate} & {\color{black}$o(t^{-p})$\par{\color{black}($q=p/2$)}} & {\color{black}\textcolor{black}{\textendash}} & {\color{black}\textcolor{black}{\textendash}} & {\color{black}$o(t^{-2})$\par{\color{black}\mbox{($\alpha>3+L\beta_\infty^2$)}}} & \SetCell[r=2]{c,m} {\textcolor{black}{$\times$}} & \SetCell[r=2]{c,m} {\color{black}\hypersetup{citecolor=black} (Continuous results only);\par Linear constraints in $\mathbb R^n$} \\
 & {\color{black}Strong} & {\color{black}$\checkmark$\par{\color{black}($q=p/2$)}} & {\color{black}\textendash} & {\color{black}\textendash} & {\color{black}$\checkmark$\par{\color{black}\mbox{($\alpha>3+L\beta_\infty^2$)}}} &  &  \\
\SetCell[r=2]{c,m} {\color{black}\hypersetup{citecolor=black}Shehu\,\cite{Shehu2026}} & {\color{black}Rate} & {\color{black}\textcolor{black}{\textendash}} & {\color{black}\textcolor{black}{\textendash}} & {\color{black}\textcolor{black}{\textendash}} & {\color{black}$o(k^{-2})$} & \SetCell[r=2]{c,m} {\color{black}Forward--backward} & \SetCell[r=2]{c,m} {\color{black}\hypersetup{citecolor=black} (Discrete results only);\par {\bfseries\boldmath $0<s<1/L$;\par $s=1/L$: not covered}} \\
 & {\color{black}Strong} & {\color{black}\textendash} & {\color{black}\textendash} & {\color{black}\textendash} & {\color{black}$\checkmark$} &  &  \\
\SetCell[r=2]{c,m} {\textbf{This work}} & {\color{black}Rate} & {\color{black}\bfseries\boldmath $o(t^{-p})$} & {\color{black}\bfseries\boldmath $o(t^{-(q+1)})$\textsuperscript{*}\par Improved rate} & {\color{black}\bfseries\boldmath $o(t^{-p})$} & {\color{black}\bfseries\boldmath $o(t^{-2})$} & {\color{black}\bfseries\boldmath $f+g$: proximal gradient;\par $g=0$: purely explicit\par\vspace{1pt} I, III: $o(k^{-p})$;\par II: $o(k^{-(q+1)})$\textsuperscript{*};\par IV: $o(k^{-2})$} & \SetCell[r=2]{c,m} {\color{black}\bfseries\boldmath $0<s\le1/L$;\par $s=1/L$: admissible} \\
 & {\color{black}Strong} & {\color{black}\bfseries\boldmath $\checkmark$} & {\color{black}\bfseries\boldmath $\checkmark$} & {\color{black}\bfseries\boldmath $\checkmark$} & {\color{black}\bfseries\boldmath $\checkmark$} & {\color{black}\bfseries\boldmath $\checkmark$ (I--IV)} &  \\
\end{tblr}
\par\vspace{0pt}
\begin{minipage}{\linewidth}\fontsize{8}{8.4}\selectfont
\color{black}\hypersetup{citecolor=black}\textit{Notes.} \textsuperscript{*} Improvement over the cited continuous and discrete rates in II (exponents $2q$ and $2r$; respective parameter ranges). $p>0$; $\checkmark$: established; Rate~\textendash: no explicit rate for the displayed parameter range; algorithm $\times$: no listed algorithm; parentheses in I--IV: subranges for the corresponding result; \cite{Alecsa2021}: objective at the extrapolated point; \cite{LiXiao2026}: absolute objective residual $|f(x(t))-f(x^*)|$, $\alpha=\delta\sqrt c$, $\beta_\infty^2=\limsup_{t\to\infty}\beta(t)^2$; \cite{Laszlo2025Composite}: leading-order damping coefficient $\alpha=2/a-1$ at $q=1$
\end{minipage}
\endgroup\end{sidewaystableorg}

\subsection{Organization}
The rest of this paper is organized as follows.
Section~\ref{sec:fast} establishes global well-posedness and gives
the first estimates for $f(x(t))-f^*$ and $\|\dot x(t)\|$.
Section~\ref{sec:strong} establishes strong convergence to $x^*$,
sharpens these estimates, and treats the case $q=1$, $p=2$, $\alpha=3$.
Section~\ref{sec:discrete} develops the proximal-gradient algorithm and its
discrete convergence analysis. Section~\ref{sec:conclusion} concludes the paper.

\section{Well-posedness and fast convergence}\label{sec:fast}
In this section, we first establish the existence and uniqueness of a global solution of
\eqref{eq:system} for every initial pair $(x_0,v_0)\in\Hh\times\Hh$. We then show
that, under the parameter conditions of Theorem~\ref{thm:boundedness}, the trajectory $x(t)$ is bounded and satisfies
$f(x(t))-f^*=O(t^{-p})$ and $\|\dot x(t)\|=O(t^{-p/2})$. Throughout the paper, $[r]_+=\max\{r,0\}$ for $r\in\Rr$, and
$\rightharpoonup$ denotes weak convergence in $\Hh$.

\begin{proposition}\label{prop:wellposed}
Let $t_0>0$. Assume that $f:\Hh\to\Rr$ is convex and continuously
Fr\'echet differentiable, that $S=\argmin f\ne\varnothing$, and
that $\nabla f$ is Lipschitz continuous on bounded subsets of $\Hh$.
Let $\alpha,c>0$, $q\in[0,1]$, and $p>0$.
Then, for every $(x_0,v_0)\in\Hh\times\Hh$, the dynamical system
\eqref{eq:system} admits a unique global classical solution
$x\in C^2([t_0,+\infty);\Hh)$ satisfying $x(t_0)=x_0$ and
$\dot x(t_0)=v_0$.
\end{proposition}
\begin{proof}
For \eqref{eq:system} written as a first-order dynamical system in
$(x(t),\dot x(t))$, the vector field at $(t,u,v)$ is
$(v,-\alpha v/t^q-\nabla f(u)-cu/t^p)$. It is continuous in $t$
and locally Lipschitz continuous in $(u,v)$, uniformly on compact
time intervals, since $\nabla f$ is Lipschitz continuous on bounded
sets and $t\ge t_0>0$. By the Cauchy--Lipschitz theorem, each
$(x_0,v_0)\in\Hh\times\Hh$ determines a unique maximal solution
$x\in C^2([t_0,T_{\max});\Hh)$, where $T_{\max}\in(t_0,+\infty]$.

On this interval, consider the energy
\[
W(t)=f(x(t))-f^*+\frac12\|\dot x(t)\|^2+\frac{c}{2t^p}\|x(t)\|^2.
\]
Differentiating $W(t)$ and using \eqref{eq:system}, we obtain
\[
\frac{d}{dt}W(t)=-\frac{\alpha}{t^q}\|\dot x(t)\|^2-\frac{cp}{2t^{p+1}}\|x(t)\|^2\le0.
\]
Thus $0\le W(t)\le W(t_0)$ for every $t\in[t_0,T_{\max})$, and hence
\[
\|\dot x(t)\|^2\le2W(t_0),\qquad \|x(t)\|^2\le\frac{2t^p}{c}W(t_0).
\]

Suppose, to the contrary, that $T_{\max}<+\infty$. Then
$\|x(t)\|^2\le 2T_{\max}^pW(t_0)/c$ and $\|\dot x(t)\|^2\le2W(t_0)$
throughout $[t_0,T_{\max})$. Since $\nabla f$ is Lipschitz continuous on
bounded subsets of $\Hh$, $\nabla f(x(t))$ is bounded as well.
Equation~\eqref{eq:system} then shows that $\ddot x(t)$ is bounded
on this interval. Since $\dot x(t)$ and $\ddot x(t)$ are bounded on $[t_0,T_{\max})$,
the map $t\mapsto(x(t),\dot x(t))$ is Lipschitz continuous and, by the completeness of $\Hh\times\Hh$,
has a limit as $t\uparrow T_{\max}$. Taking
$\lim_{t\uparrow T_{\max}}(x(t),\dot x(t))$ as initial data at
$T_{\max}$ extends the solution beyond $T_{\max}$,
contradicting maximality. Hence $T_{\max}=+\infty$.
This completes the proof.
\end{proof}

The following lemma gives an upper bound for $H(t)$ from a differential
inequality for $\frac{d}{dt}H(t)+\eta H(t)/t$.

\begin{lemma}\label{lem:comparison-continuous}
Let $\eta>0$, $T_0>0$, and let
$H:[T_0,+\infty)\to\Rr$ be locally absolutely continuous.
Assume that there exists a locally integrable function
$e:[T_0,+\infty)\to\Rr$ such that $e(t)\to0$ and
\[
\frac{d}{dt}H(t)+\frac\eta tH(t)\le\frac{e(t)}t
\qquad\text{for almost every }t\ge T_0.
\]
Then $\limsup_{t\to\infty}H(t)\le0$.
If instead $e(t)\le C$ for all sufficiently large $t$, then
$H(t)$ is bounded above for all sufficiently large $t$.
\end{lemma}
\begin{proof}
Let $\epsilon>0$. Choose $T\ge T_0$
such that $e(t)\le\epsilon$ for every $t\ge T$.
Multiplying the differential inequality by $t^\eta$,
integrating over $[T,t]$, and dividing by $t^\eta$, we obtain
\[
H(t)\le\left(\frac Tt\right)^\eta H(T)
+\frac\epsilon\eta\left[1-\left(\frac Tt\right)^\eta\right].
\]
Letting $t\to+\infty$ yields $\limsup_{t\to\infty}H(t)\le\epsilon/\eta$.
Since $\epsilon>0$ is arbitrary, $\limsup_{t\to\infty}H(t)\le0$.
Finally, if $e(t)\le C$ for $t\ge T$, integration of
$\frac{d}{ds}(s^\eta H(s))\le Cs^{\eta-1}$ over $[T,t]$ gives
\[
H(t)\le\left(\frac Tt\right)^\eta H(T)
+\frac C\eta\left[1-\left(\frac Tt\right)^\eta\right]
\le\max\{H(T),C/\eta\}.
\]
This completes the proof.
\end{proof}

To prove boundedness of $x(t)$ and estimate $f(x(t))-f^*$ and
$\|\dot x(t)\|$, we introduce the following energy function along a
trajectory generated by the dynamical system \eqref{eq:system}. Let $x^*=P_S(0)$ and choose $b>p$ if
$0\le q<1$, and $p<b<\alpha-p/2$ if $q=1$. For $t\ge t_0$, define
\begin{equation}\label{eq:energy-square}
\begin{aligned}
\E(t)={}&t^p\bigl(f(x(t))-f^*\bigr)+\frac{t^{p-2}}{2}
\left\|t\dot x(t)+b\bigl(x(t)-x^*\bigr)\right\|^2\\
&+\frac{b\alpha t^{p-q-1}-b(p+b-1)t^{p-2}}2\|x(t)-x^*\|^2+\frac c2\|x(t)\|^2.
\end{aligned}
\end{equation}

\begin{theorem}\label{thm:boundedness}
Let $x(\cdot)$ be a trajectory generated by the dynamical system \eqref{eq:system}. Assume that
$\nabla f$ is Lipschitz continuous on bounded subsets of $\Hh$, that
$c>0$, and that one of the following conditions holds:
\begin{enumerate}[label=\textup{(\roman*)},leftmargin=1.8em]
\item $0\le q<1$, $0<p\le q+1$, and $\alpha>0$.
\item $q=1$, $0<p<2$, and $\alpha\ge3$.
\item $q=1$, $p=2$, and $\alpha>3$.
\end{enumerate}
Then $x(t)$ is bounded on $[t_0,+\infty)$, and
\begin{equation}\label{eq:bigO-continuous}
f(x(t))-f^*=O(t^{-p}),\qquad
\|\dot x(t)\|=O(t^{-p/2}).
\end{equation}
Moreover, the energy $\E(t)$ is bounded on $[t_0,+\infty)$.
\end{theorem}
\begin{proof}
Differentiating \eqref{eq:energy-square} and using
\eqref{eq:system}, we obtain
\begin{equation}\label{eq:energy-derivative}
\begin{aligned}
\frac{d}{dt}\E(t)={}&pt^{p-1}\bigl(f(x(t))-f^*\bigr)-bt^{p-1}\langle\nabla f(x(t)),\bigl(x(t)-x^*\bigr)\rangle\\
&-\bigl[\alpha t^{p-q}-(b+p/2)t^{p-1}\bigr]\|\dot x(t)\|^2 -\frac{bc}{t}\langle x(t),\bigl(x(t)-x^*\bigr)\rangle
\\
&+\frac{b\alpha(p-q-1)t^{p-q-2}-b(p-1)(p-2)t^{p-3}}2\|x(t)-x^*\|^2.
\end{aligned}
\end{equation}

We next show that there exist $T\ge\max\{t_0,1\}$ and $\nu>0$
such that $b\alpha t^{p-q-1}-b(p+b-1)t^{p-2}$ is nonnegative
and bounded on $[T,+\infty)$,
\begin{equation}\label{eq:velocity-coefficient}
\alpha t^{p-q}-(b+p/2)t^{p-1}\ge\nu t^{p-1},
\end{equation}
and
\begin{equation}\label{eq:rho-coefficient}
\rho(t):=\frac12\bigl[b\alpha(p-q-1)t^{p-q-1}
-b(p-1)(p-2)t^{p-2}\bigr]_+\to0.
\end{equation}
For $0\le q<1$, $t^{q-1}\to0$ and $p-q-1\le0$ show that
$b\alpha t^{p-q-1}-b(p+b-1)t^{p-2}$ is eventually nonnegative and bounded.
Moreover, $\alpha t^{1-q}\to+\infty$ gives
\eqref{eq:velocity-coefficient} for some $\nu>0$.
Finally, $p-q-1\le0$ and $p<2$ give
\[
0\le\rho(t)\le\frac b2|(p-1)(p-2)|t^{p-2}\to0.
\]
In particular, at the boundary $p=q+1$ the factor $p-q-1$ in
\eqref{eq:rho-coefficient} vanishes. The two coefficients then satisfy
\[
 b\alpha t^{p-q-1}-b(p+b-1)t^{p-2}
 =b\alpha-b(q+b)t^{q-1}\to b\alpha,\qquad
 \rho(t)=\tfrac12 bq(1-q)t^{q-1}\to0 .
\]

For $q=1$, let $\nu=\alpha-b-p/2>0$. Then
\begin{align*}
b\alpha t^{p-q-1}-b(p+b-1)t^{p-2}
&=b(\alpha-p+1-b)t^{p-2},\\
\alpha t^{p-q}-(b+p/2)t^{p-1}&=\nu t^{p-1}.
\end{align*}
Since $b<\alpha-p/2$, we have $\alpha-p+1-b>1-p/2\ge0$.
Since $p\le2$, $b(\alpha-p+1-b)t^{p-2}$ is nonnegative and bounded
for $t\ge T$.
Furthermore,
\[
\rho(t)=\frac12\bigl[b(\alpha-p+1)(p-2)t^{p-2}\bigr]_+=0,
\]
because $\alpha-p+1>0$ and $p-2\le0$.

By convexity,
$\langle\nabla f(x(t)),x(t)-x^*\rangle\ge f(x(t))-f^*$.
Writing $\langle x(t),x(t)-x^*\rangle
=\|x(t)-x^*\|^2+\langle x^*,x(t)-x^*\rangle$ in
\eqref{eq:energy-derivative} and using \eqref{eq:velocity-coefficient}
and \eqref{eq:rho-coefficient}, we obtain
\begin{equation}\label{eq:basic-dissipation}
\begin{aligned}
\frac{d}{dt}\E(t)\le{}&-(b-p)t^{p-1}\bigl(f(x(t))-f^*\bigr)-\nu t^{p-1}\|\dot x(t)\|^2\\
&-\frac{bc-\rho(t)}t\|x(t)-x^*\|^2
-\frac{bc}{t}\langle x^*,x(t)-x^*\rangle.
\end{aligned}
\end{equation}
Increase $T$ so that $\rho(t)\le bc/4$ for $t\ge T$.
By Cauchy--Schwarz and Young's inequality,
\[
-\frac{bc}{t}\langle x^*,x(t)-x^*\rangle
\le\frac{bc}{2t}\|x(t)-x^*\|^2+\frac{bc}{2t}\|x^*\|^2.
\]
Inserting this upper bound for $-(bc/t)\langle x^*,x(t)-x^*\rangle$
in \eqref{eq:basic-dissipation} and using $bc-\rho(t)\ge3bc/4$ gives
\begin{equation}\label{eq:bounded-dissipation}
\begin{aligned}
\frac{d}{dt}\E(t)\le{}&-(b-p)t^{p-1}\bigl(f(x(t))-f^*\bigr)-\nu t^{p-1}\|\dot x(t)\|^2\\
&-\frac{bc}{4t}\|x(t)-x^*\|^2+\frac{bc}{2t}\|x^*\|^2.
\end{aligned}
\end{equation}
To bound $\E(t)$ from above, we use
\begin{align}
\frac{t^{p-2}}{2}\left\|t\dot x(t)+b\bigl(x(t)-x^*\bigr)\right\|^2
&\le t^p\|\dot x(t)\|^2+b^2t^{p-2}\|x(t)-x^*\|^2,\label{eq:continuous-square-bound}\\
\frac c2\|x(t)\|^2&\le c\|x(t)-x^*\|^2+c\|x^*\|^2.\notag
\end{align}
Because $p\le2$, $T\ge1$, and the coefficient
$b\alpha t^{p-q-1}-b(p+b-1)t^{p-2}$ is bounded, we may take
\[
K_0=b^2+\frac12\sup_{t\ge T}\bigl[b\alpha t^{p-q-1}-b(p+b-1)t^{p-2}\bigr]+c>0.
\]
With this choice of $K_0$, \eqref{eq:energy-square} gives
\begin{equation}\label{eq:energy-upper}
0\le\E(t)\le t^p\bigl(f(x(t))-f^*\bigr)+t^p\|\dot x(t)\|^2
+K_0\|x(t)-x^*\|^2+c\|x^*\|^2.
\end{equation}
Choose
\[
0<\eta_0<\min\{b-p,\nu,bc/(4K_0)\}.
\]
Multiplying \eqref{eq:energy-upper} by $\eta_0/t$, adding
\eqref{eq:bounded-dissipation}, and using the choice of $\eta_0$, we obtain
\[
\E'(t)+\frac{\eta_0}{t}\E(t)
\le\frac{c(b/2+\eta_0)}{t}\|x^*\|^2.
\]
Lemma~\ref{lem:comparison-continuous} shows that $\E(t)$
is bounded. Since all summands in \eqref{eq:energy-square} are
nonnegative for $t\ge T$, each of
\[
\frac c2\|x(t)\|^2,\qquad t^p\bigl(f(x(t))-f^*\bigr),\qquad
\frac{t^{p-2}}2\|t\dot x(t)+b(x(t)-x^*)\|^2
\]
is bounded above by $\E(t)$. Finally,
\[
t^{p/2}\|\dot x(t)\|\le
t^{p/2-1}\|t\dot x(t)+b\bigl(x(t)-x^*\bigr)\|+b t^{p/2-1}\|x(t)-x^*\|,
\]
where $bt^{p/2-1}\|x(t)-x^*\|$ is bounded since $p\le2$ and
$x(t)$ is bounded.
This proves \eqref{eq:bigO-continuous}.
This completes the proof.
\end{proof}

\section{Strong convergence and improved rates}\label{sec:strong}
In this section, we prove that, under the assumptions of
Theorem~\ref{thm:boundedness}, $x(t)$ converges strongly to the
minimum-norm solution $x^*$. Under the same assumptions, we improve
the estimates in \eqref{eq:bigO-continuous} to $f(x(t))-f^*=o(t^{-p})$
and $\|\dot x(t)\|=o(t^{-p/2})$. For $q=1$, $p=2$, and $\alpha=3$, we establish \eqref{eq:critical-rates}
for $f(x(t))-f^*$ and $\|\dot x(t)\|$ and prove the logarithmic
average estimate in \eqref{eq:critical-average}.

\begin{theorem}\label{thm:continuous}
Let $x(\cdot)$ be a trajectory generated by the dynamical system \eqref{eq:system}
and let $x^*=P_S(0)$. Assume that $\nabla f$ is Lipschitz continuous
on bounded subsets of $\Hh$, $c>0$, and
$q$, $p$, and $\alpha$ satisfy one of the three conditions in Theorem~\ref{thm:boundedness}. Then
\begin{equation*}
x(t)\to x^*,\qquad f(x(t))-f^*=o(t^{-p}),\qquad
\|\dot x(t)\|=o(t^{-p/2})
\end{equation*}
as $t\to\infty$.
\end{theorem}
\begin{proof}
It follows from Theorem~\ref{thm:boundedness} that $x(t)$ is
bounded and $f(x(t))\to f^*$. Since $x^*=P_S(0)$,
\[
\langle x^*,u-x^*\rangle\ge0\qquad\text{for every }u\in S.
\]
We claim that
\begin{equation}\label{eq:continuous-projection-limit}
\liminf_{t\to\infty}\langle x^*,x(t)-x^*\rangle\ge0.
\end{equation}
Suppose, to the contrary, that there exist $\epsilon>0$ and
$t_n\to+\infty$ such that
\[
\langle x^*,x(t_n)-x^*\rangle\le-\epsilon
\qquad\text{for every }n.
\]
Since $(x(t_n))$ is bounded, it admits a weakly convergent
subsequence, still denoted by $(x(t_n))$, with limit $\bar x\in\Hh$.
By the weak lower semicontinuity of $f$, we have
\[
f^*\le f(\bar x)\le\liminf_{n\to\infty}f(x(t_n))=f^*.
\]
Thus $\bar x\in S$. Since $x(t_n)\rightharpoonup\bar x$ and
$\langle x^*,x(t_n)-x^*\rangle\le-\epsilon$, we obtain
\[
0\le\langle x^*,\bar x-x^*\rangle
=\lim_{n\to\infty}\langle x^*,x(t_n)-x^*\rangle
\le-\epsilon,
\]
a contradiction. This proves \eqref{eq:continuous-projection-limit}.
In particular, for every $\epsilon>0$ there exists $T_\epsilon$ such that
$\langle x^*,x(t)-x^*\rangle\ge-\epsilon$ for all $t\ge T_\epsilon$.
Hence $0\le[-\langle x^*,x(t)-x^*\rangle]_+\le\epsilon$ for such $t$, and therefore
\[
\lim_{t\to\infty}[-\langle x^*,x(t)-x^*\rangle]_+=0.
\]

To prove strong convergence, define the shifted energy
\begin{equation*}
\Eh(t):=\E(t)-\frac c2\|x^*\|^2.
\end{equation*}
Using $\|x(t)\|^2-\|x^*\|^2
=\|x(t)-x^*\|^2+2\langle x^*,x(t)-x^*\rangle$ in
\eqref{eq:energy-square}, we obtain
\begin{equation}\label{eq:shift-square}
\begin{aligned}
\Eh(t)={}&t^p\bigl(f(x(t))-f^*\bigr)+\frac{t^{p-2}}{2}
\left\|t\dot x(t)+b\bigl(x(t)-x^*\bigr)\right\|^2\\
&+\frac{b\alpha t^{p-q-1}-b(p+b-1)t^{p-2}+c}{2}\|x(t)-x^*\|^2 +c\langle x^*,x(t)-x^*\rangle.
\end{aligned}
\end{equation}
We use \eqref{eq:continuous-square-bound} to estimate
the squared norm in \eqref{eq:shift-square}.
Since $p\le2$, we have $t^{p-2}\le1$ for $t\ge T\ge1$.
In the proof of Theorem~\ref{thm:boundedness}, we showed that
$b\alpha t^{p-q-1}-b(p+b-1)t^{p-2}$ is nonnegative and bounded for $t\ge T$.
Thus, taking
\[
K=b^2+\frac12\sup_{s\ge T}\bigl[b\alpha s^{p-q-1}-b(p+b-1)s^{p-2}\bigr]+\frac c2,
\]
and collecting the terms in $\|x(t)-x^*\|^2$ in \eqref{eq:shift-square}, we obtain
\begin{equation}\label{eq:shift-upper}
\Eh(t)\le t^p\bigl(f(x(t))-f^*\bigr)+t^p\|\dot x(t)\|^2
+K\|x(t)-x^*\|^2+c\langle x^*,x(t)-x^*\rangle
\end{equation}
for all sufficiently large $t$. We next choose
\[
0<\eta<\min\{b-p,\nu,bc/(2K),b\}.
\]
Since $\frac{d}{dt}\Eh(t)=\frac{d}{dt}\E(t)$, adding
$(\eta/t)$ times \eqref{eq:shift-upper} to \eqref{eq:basic-dissipation} gives
\begin{align*}
\frac{d}{dt}\Eh(t)+\frac\eta t\Eh(t)
\le{}&-(b-p-\eta)t^{p-1}\bigl(f(x(t))-f^*\bigr)
-(\nu-\eta)t^{p-1}\|\dot x(t)\|^2\\
&-\frac{bc-\rho(t)-\eta K}{t}\|x(t)-x^*\|^2
-\frac{c(b-\eta)}t\langle x^*,x(t)-x^*\rangle.
\end{align*}
By the choice of $\eta$, $b-p-\eta>0$ and $\nu-\eta>0$. Moreover,
$\eta K<bc/2$ and $\rho(t)\to0$, so $bc-\rho(t)-\eta K\ge0$ for all
sufficiently large $t$. It follows that
\begin{equation}\label{eq:shift-comparison}
\frac{d}{dt}\Eh(t)+\frac\eta t\Eh(t)
\le\frac{c(b-\eta)}t[-\langle x^*,x(t)-x^*\rangle]_+.
\end{equation}
Since $c(b-\eta)[-\langle x^*,x(t)-x^*\rangle]_+\to0$,
Lemma~\ref{lem:comparison-continuous} applied to \eqref{eq:shift-comparison}
gives $\limsup_{t\to\infty}\Eh(t)\le0$.
We now use the lower bound in \eqref{eq:shift-square} to control the
distance and the objective error directly.
Since $b\alpha t^{p-q-1}-b(p+b-1)t^{p-2}\ge0$ for $t\ge T$,
\eqref{eq:shift-square} gives
\begin{align*}
0&\le t^p\bigl(f(x(t))-f^*\bigr)
+\frac{t^{p-2}}{2}\bigl\|t\dot x(t)+b\bigl(x(t)-x^*\bigr)\bigr\|^2
+\frac c2\|x(t)-x^*\|^2\\
&\le \Eh(t)-c\langle x^*,x(t)-x^*\rangle
\le \Eh(t)+c[-\langle x^*,x(t)-x^*\rangle]_+.
\end{align*}
Since $\limsup_{t\to\infty}\Eh(t)\le0$ and
$[-\langle x^*,x(t)-x^*\rangle]_+\to0$, the right-hand side has upper
limit at most zero. It is nonnegative by the displayed inequalities,
so it tends to zero. It follows also that $\Eh(t)\to0$.
Each of the three terms on the left therefore tends to zero, which gives
\[
\|x(t)-x^*\|\to0,\qquad t^p\bigl(f(x(t))-f^*\bigr)\to0,\qquad
t^{p/2}\dot x(t)+b t^{p/2-1}\bigl(x(t)-x^*\bigr)\to0.
\]
Since $p\le2$ and $x(t)\to x^*$, we also have
$b t^{p/2-1}\bigl(x(t)-x^*\bigr)\to0$.
Thus $t^{p/2}\dot x(t)\to0$.
This completes the proof.
\end{proof}

Taking $p=q+1$ in Theorem~\ref{thm:continuous} yields the following corollary.

\begin{corollary}\label{cor:boundary}
Assume that $f:\Hh\to\Rr$ is convex and continuously Fr\'echet differentiable,
that $\nabla f$ is Lipschitz continuous on bounded subsets of $\Hh$, and
that $S=\argmin f\ne\varnothing$. Let $x^*=P_S(0)$ and $c>0$.
\begin{enumerate}[label=\textup{(\roman*)},leftmargin=1.8em]
\item Let $0\le q<1$, $p=q+1$, and $\alpha>0$. For every trajectory
$x(\cdot)$ generated by the dynamical system
\[
\ddot x(t)+\frac{\alpha}{t^q}\dot x(t)+\nabla f(x(t))+\frac{c}{t^{q+1}}x(t)=0,
\qquad t\ge t_0>0,
\]
with arbitrary initial data, we have, as $t\to+\infty$,
\[
x(t)\to x^*\ \text{strongly in }\Hh,\quad f(x(t))-f^*=o(t^{-(q+1)}),\quad
\|\dot x(t)\|=o(t^{-(q+1)/2}).
\]
\item Let $q=1$, $p=2$, and $\alpha>3$. For every trajectory $x(\cdot)$
generated by the dynamical system
\[
\ddot x(t)+\frac{\alpha}{t}\dot x(t)+\nabla f(x(t))+\frac{c}{t^2}x(t)=0,
\qquad t\ge t_0>0,
\]
with arbitrary initial data, we have, as $t\to+\infty$,
\[
x(t)\to x^*\ \text{strongly in }\Hh,\qquad
f(x(t))-f^*=o(t^{-2}),\qquad \|\dot x(t)\|=o(t^{-1}).
\]
\end{enumerate}
\end{corollary}

Corollary~\ref{cor:boundary} answers the above \textbf{open questions} on the
critical line $p=q+1$ by establishing strong convergence to $x^*$ without
an eventual ball condition. Our proof controls $\|x(t)-x^*\|$ directly and
yields sharper little-$o$ bounds for both the objective residual and the velocity,
as the following three comparisons show.
\begin{enumerate}[label=\textup{(\roman*)},leftmargin=1.8em]
\item For $0<q<1$ and $0<p<q+1$, L\'aszl\'o~\cite[Theorem~10]{Laszlo2023}
proved strong convergence to $x^*$ by tracking the minimizer $z(t)$ of
$u\mapsto f(u)+\tfrac{c}{2t^p}\|u\|^2$ and estimating $\|\dot z(t)\|$.
In the single-objective case, Bo\c{t} and Sonntag~\cite[Theorems~4.7 and~4.8]{BotSonntag2026}
likewise deduced strong convergence from $\|x(t)-z(t)\|\to0$ and $z(t)\to x^*$.
At $p=q+1$, however, L\'aszl\'o~\cite[Theorem~1\textup{(i)} and Remark~2]{Laszlo2023}
obtained $f(x(t))-f^*=O(t^{-2q})$ and $\|\dot x(t)\|=O(t^{-q})$ but left open
whether $x(t)$ converges. We use the new energy function $\E(t)$ in \eqref{eq:energy-square}
and the projection property of $x^*$ to estimate $\|x(t)-x^*\|$ directly.
Corollary~\ref{cor:boundary}\textup{(i)} thus establishes strong convergence of every
trajectory to $x^*$ without an eventual ball condition and sharpens the two estimates
to $o(t^{-(q+1)})$ and $o(t^{-(q+1)/2})$, respectively, with $q+1>2q$.
These conclusions extend to constant damping ($q=0$, $p=1$).

\item For $q=1$, $0<p<2$, and $\alpha\ge3$, Bo\c{t} and
Sonntag~\cite[Theorem~4.9]{BotSonntag2026} obtained $f(x(t))-f^*=O(t^{-p})$
and $\|\dot x(t)\|=O(t^{-p/2})$ for bounded trajectories in the single-objective
case. Their theorem leaves the limit of $x(t)$ undetermined.
Under the same parameter conditions, Theorem~\ref{thm:continuous} sharpens both
bounds to the corresponding little-$o$ estimates and proves that the whole
trajectory converges strongly to the minimum-norm solution $x^*$ without an
eventual ball condition.

\item At the critical exponent $p=2$, Attouch et al.~\cite[Introduction,
item~(iii)]{Attouch2022} explicitly left open whether the whole trajectory
converges strongly to the minimum-norm solution $x^*$ for
$\varepsilon(t)=t^{-2}$. Attouch and L\'aszl\'o~\cite[Remark~4 and
Theorem~14]{AttouchLaszlo2024} discussed the same strong-convergence
question for the regularization $c/t^2$.
For $\alpha>3$, Attouch and L\'aszl\'o~\cite{AttouchLaszlo2024} proved that $\liminf_{t\to\infty}\|x(t)-x^*\|=0$
and obtained strong convergence under the additional assumption that the
trajectory eventually stays in $B(0,\|x^*\|)$ or in its complement.
Corollary~\ref{cor:boundary}\textup{(ii)}
answers this critical strong-convergence question for $\alpha>3$,
covering the damping range of \cite[Theorem~14]{AttouchLaszlo2024}. For every $\alpha>3$ and $c>0$, every trajectory in a
real Hilbert space satisfies $\lim_{t\to\infty}\|x(t)-x^*\|=0$ without
the ball condition. The corollary also sharpens the estimates of \cite{AttouchLaszlo2024} to
$f(x(t))-f^*=o(t^{-2})$ and $\|\dot x(t)\|=o(t^{-1})$.
\end{enumerate}

It remains to consider $q=1$ and $p=2$ when $\alpha=3$. In this case,
the interval $2<b<\alpha-1$ used in the proof of
Corollary~\ref{cor:boundary}\textup{(ii)} is empty. Taking $b=2$ in
\eqref{eq:energy-derivative}, we derive \eqref{eq:critical-rates}
for $f(x(t))-f^*$ and $\|\dot x(t)\|$, together with the limit
in \eqref{eq:critical-average} for the logarithmic average of
$\|x(t)-x^*\|^2$.

\begin{theorem}\label{thm:critical}
Let $x(\cdot)$ be a trajectory generated by the dynamical system \eqref{eq:system}, let $x^*=P_S(0)$,
and take $q=1$, $p=2$, $\alpha=3$, and $c>0$.
Assume that $\nabla f$ is Lipschitz continuous on bounded subsets
of $\Hh$. Then
\begin{equation}\label{eq:critical-rates}
f(x(t))-f^*=o\left(\frac{\log t}{t^2}\right),\qquad
\|\dot x(t)\|=o\left(\frac{\sqrt{\log t}}t\right).
\end{equation}
Moreover, for each fixed $T>\max\{t_0,1\}$,
\begin{equation}\label{eq:critical-average}
\frac1{\log(t/T)}\int_T^t\frac{\|x(s)-x^*\|^2}{s}\,ds\to0,
\qquad
\liminf_{t\to\infty}\|x(t)-x^*\|=0.
\end{equation}
\end{theorem}
\begin{proof}
Set
\[
\widetilde{\E}(t)=t^2\bigl(f(x(t))-f^*\bigr)+\frac12\|t\dot x(t)+2\bigl(x(t)-x^*\bigr)\|^2
+\frac c2\|x(t)\|^2.
\]
The derivative identity \eqref{eq:energy-derivative} also holds for $b=2$.
Substituting the present parameters and using
$2\langle x(t),x(t)-x^*\rangle
=\|x(t)-x^*\|^2+\|x(t)\|^2-\|x^*\|^2$, we get
\begin{equation}\label{eq:critical-identity}
\frac{d}{dt}\widetilde{\E}(t)=-2t\bigl(\langle\nabla f(x(t)),x(t)-x^*\rangle-(f(x(t))-f^*)\bigr)
-\frac ct\bigl(\|x(t)-x^*\|^2+\|x(t)\|^2-\|x^*\|^2\bigr).
\end{equation}
By convexity, $\langle\nabla f(x(t)),x(t)-x^*\rangle\ge f(x(t))-f^*$.
Thus \eqref{eq:critical-identity} gives
$\frac{d}{dt}\widetilde{\E}(t)\le c\|x^*\|^2/t$, and integration from $t_0$ to $t$
yields $\widetilde{\E}(t)=O(\log t)$. Since $t^2\bigl(f(x(t))-f^*\bigr)\le\widetilde{\E}(t)$,
we have $f(x(t))\to f^*$.
We claim that $[\|x^*\|^2-\|x(t)\|^2]_+\to0$.
Indeed, otherwise there would exist $\epsilon>0$ and
$t_n\to+\infty$ such that
$\|x(t_n)\|^2\le\|x^*\|^2-\epsilon$ for every $n$.
The sequence $(x(t_n))$ is bounded, so, after passing to a
subsequence, we have $x(t_n)\rightharpoonup\bar x$.
The weak lower semicontinuity of $f$ gives
$f^*\le f(\bar x)\le\liminf_{n\to\infty}f(x(t_n))=f^*$,
and hence $\bar x\in S$. Since $x^*$ has minimum norm in $S$,
the weak lower semicontinuity of the norm yields
\[
\|x^*\|^2\le\|\bar x\|^2
\le\liminf_{n\to\infty}\|x(t_n)\|^2
\le\|x^*\|^2-\epsilon.
\]
This is a contradiction.
Fix $\epsilon>0$. By the limit just proved, there exists $T_\epsilon\ge T$
such that $\|x^*\|^2-\|x(s)\|^2\le\epsilon$ for $s\ge T_\epsilon$.
Integrating \eqref{eq:critical-identity} from $T_\epsilon$ to $t$ and
using convexity gives
\[
 \widetilde{\E}(t)+c\int_{T_\epsilon}^t\frac{\|x(s)-x^*\|^2}{s}\,ds
 \le \widetilde{\E}(T_\epsilon)+c\epsilon\log(t/T_\epsilon).
\]
For fixed $\epsilon$, the integral over $[T,T_\epsilon]$ is finite.
Adding this integral with weight $c$ on both sides and dividing by
$\log(t/T)$, we obtain
\[
 0\le\limsup_{t\to\infty}
 \frac{\widetilde{\E}(t)+c\int_T^t\|x(s)-x^*\|^2\,ds/s}{\log(t/T)}
 \le c\epsilon .
\]
Letting $\epsilon\downarrow0$ and using the nonnegativity of both terms in
the numerator, we get $\widetilde{\E}(t)/\log t\to0$ and the first
limit in \eqref{eq:critical-average}.
If $\|x(s)-x^*\|\ge\delta>0$ for every $s\ge T_1\ge T$, then,
for $t>T_1$,
\[
\frac1{\log(t/T)}\int_T^t\frac{\|x(s)-x^*\|^2}{s}\,ds
\ge\delta^2\frac{\log(t/T_1)}{\log(t/T)}\longrightarrow\delta^2 .
\]
This contradicts the vanishing logarithmic average. Hence
$\liminf_{t\to\infty}\|x(t)-x^*\|=0$.

The definition of $\widetilde{\E}(t)$ gives
$t^2\bigl(f(x(t))-f^*\bigr)=o(\log t)$,
$\|t\dot x(t)+2\bigl(x(t)-x^*\bigr)\|=o(\sqrt{\log t})$, and
$\|x(t)\|=o(\sqrt{\log t})$. Hence
$\|x(t)-x^*\|=o(\sqrt{\log t})$, and $t\|\dot x(t)\|\le\|t\dot x(t)+2(x(t)-x^*)\|+2\|x(t)-x^*\|
=o(\sqrt{\log t})$.
This completes the proof.
\end{proof}

\section{An inertial proximal-gradient algorithm}\label{sec:discrete}
In this section, we extend the discretization of \eqref{eq:system} to obtain an
inertial proximal-gradient algorithm for the composite minimization problem
\[
\min_{x\in\Hh} F(x),\qquad F=f+g,
\]
where $f:\Hh\to\Rr$ is convex and continuously Fr\'echet differentiable,
$\nabla f$ is globally $L$-Lipschitz continuous with $L>0$, and
$g:\Hh\to(-\infty,+\infty]$ is proper, lower semicontinuous, and convex.
In this section, we set $S:=\argmin F\ne\varnothing$, $F^*:=\min F$,
and $x^*:=P_S(0)$. Suppose that $0<s\le1/L$.
For the same values of $q$, $p$, and $\alpha$ as in
Theorem~\ref{thm:continuous}, we prove that $(x_k)$ converges
strongly to $x^*$ and satisfies $F(x_k)-F^*=o(k^{-p})$ and
$\|x_k-x_{k-1}\|=o(k^{-p/2})$.
For $s>0$ and $x\in\Hh$, the proximal operator is defined by
$\operatorname{prox}_{sg}(x)
=\argmin_{y\in\Hh}\left\{g(y)+\frac1{2s}\|y-x\|^2\right\}$.

\subsection{Discretization and the proposed algorithm}
Fix $s>0$ and let $t_k=k\sqrt{s}$. We approximate $\ddot x(t_k)$
by $(x_{k+1}-2x_k+x_{k-1})/s$ and $\dot x(t_k)$ by
$(x_k-x_{k-1})/\sqrt{s}$. Evaluating $\nabla f$ at $\bar x_k$ and
the Tikhonov term at $x_{k+1}$ gives a discretization of \eqref{eq:system} when $g=0$.
For the composite objective, we also evaluate $\partial g$ at $x_{k+1}$
and obtain
\begin{equation}\label{eq:finite-difference}
\begin{aligned}
0\in{}&\frac{x_{k+1}-2x_k+x_{k-1}}{s}+\nabla f(\bar x_k) +\frac{\alpha}{(k\sqrt{s})^q}
\frac{k}{k-1+\alpha s^{(1-q)/2}k^{1-q}}
\frac{x_k-x_{k-1}}{\sqrt{s}}\\
&+\frac{c}{(k\sqrt{s})^p}
\frac{k}{k-1+\alpha s^{(1-q)/2}k^{1-q}}x_{k+1}+\partial g(x_{k+1}),
\end{aligned}
\end{equation}
where $\bar x_k$ is defined by \eqref{eq:extrapolated-point}
in Algorithm~\ref{alg:explicit}. Multiplying \eqref{eq:finite-difference}
by $s$ and using \eqref{eq:extrapolated-point}, we obtain the update
\eqref{eq:update-equation}.
When $g=0$, \eqref{eq:update-equation} reduces to the explicit gradient update.
This gives the following algorithm.

\begin{algorithm}[htbp]
\caption{Tikhonov-regularized inertial proximal-gradient algorithm}
\label{alg:explicit}
\DontPrintSemicolon
\textbf{Parameters:} Choose $\alpha,c>0$, $0\le q\le1$, $p>0$,
and $0<s\le 1/L$\;
\textbf{Initialization:} Choose $x_1,x_2\in\operatorname{dom}g$\;
\For{$k=2,3,\ldots$}{
Compute the extrapolated point
\begin{equation}\label{eq:extrapolated-point}
\bar x_k=x_k+
\frac{k-1}{k-1+\alpha s^{(1-q)/2}k^{1-q}}(x_k-x_{k-1}).
\end{equation}
Update
\begin{equation}\label{eq:update-equation}
\begin{aligned}
x_{k+1}={}&\operatorname{prox}_{s\left(1+\frac{cs^{1-p/2}}{k^{p-1}(k-1+\alpha s^{(1-q)/2}k^{1-q})}\right)^{-1}g}\\
&\quad\left[\left(1+\frac{cs^{1-p/2}}{k^{p-1}(k-1+\alpha s^{(1-q)/2}k^{1-q})}\right)^{-1}
\bigl(\bar x_k-s\nabla f(\bar x_k)\bigr)\right].
\end{aligned}
\end{equation}
}
\end{algorithm}

To compare Algorithm~\ref{alg:explicit} with accelerated gradient methods,
take $q=1$ and $p=2$. Then
\begin{equation}\label{eq:algorithm-critical}
\begin{aligned}
\bar x_k&=x_k+\frac{k-1}{k+\alpha-1}(x_k-x_{k-1}),\\
x_{k+1}&=\operatorname{prox}_{s\left(1+\frac{c}{k(k+\alpha-1)}\right)^{-1}g}
\left[\left(1+\frac{c}{k(k+\alpha-1)}\right)^{-1}
\bigl(\bar x_k-s\nabla f(\bar x_k)\bigr)\right].
\end{aligned}
\end{equation}
For $\alpha>3$, setting $c=0$ in \eqref{eq:algorithm-critical} recovers
the Chambolle--Dossal variant~\cite{ChambolleDossal2015} of
FISTA. For $c>0$, Algorithm~\ref{alg:explicit}
treats a single Tikhonov term at $x_{k+1}$ together with
$\partial g(x_{k+1})$, while evaluating the gradient at $\bar x_k$.
This differs from the extrapolated-point regularization
in~\cite{AttouchCabot2018JOTA,Shehu2026}.
When $g=0$, this implicit treatment still yields a purely explicit gradient algorithm.
Combined with the chosen inertia, this design yields the ball-free strong
convergence to $x^*$ and rates in Theorem~\ref{thm:discrete}, including the critical
case $q=1$, $p=2$, and $\alpha>3$.
L\'aszl\'o~\cite{Laszlo2025Composite} uses two Tikhonov terms and obtains
the objective rate $O(k^{-2})$ in this case without establishing
convergence of the iterates.
Shehu~\cite{Shehu2026} obtains the critical rates and minimum-norm
strong convergence under $0<s<1/L$, whereas our result also allows
the endpoint stepsize $s=1/L$.
On $p=q+1$ with $0<q<1$, L\'aszl\'o~\cite{Laszlo2025} explicitly
leaves weak and strong convergence of the iterates unresolved;
the corresponding trajectory-convergence gap is identified
in~\cite{Laszlo2023}.
Our discretization establishes minimum-norm strong convergence and
$F(x_k)-F^*=o(k^{-(q+1)})$ on this boundary, also covering $q=0$.

\subsection{Convergence analysis}
In this subsection, we estimate the energy difference $\E_{k+1}-\E_k$ for
Algorithm~\ref{alg:explicit} and use this estimate to prove that
$x_k\to x^*$ strongly under the parameter conditions of Theorem~\ref{thm:continuous}.
We also estimate $F(x_k)-F^*$ and $\|x_k-x_{k-1}\|$, including
the case $q=1$, $p=2$, $\alpha=3$.

To analyze the convergence of Algorithm~\ref{alg:explicit}, we introduce
a sequence $(\E_k)$ analogous to the continuous energy $\E(t)$ in
\eqref{eq:energy-square}. Let $x^*=P_S(0)$ and fix $b>0$.
For $k\ge1$, define
\begin{equation}\label{eq:discrete-energy}
\begin{aligned}
\E_{k+1}={}&sk^{p-2}\bigl(k-1+\alpha s^{(1-q)/2}k^{1-q}\bigr)^2
                  \bigl(F(x_{k+1})-F^*\bigr)\\
&+\frac{k^{p-2}}2\left\|\bigl(k-1+\alpha s^{(1-q)/2}k^{1-q}\bigr)
     (x_{k+1}-x_k)+b(x_k-x^*)\right\|^2\\
&+\frac b2\left[k^{p-2}\bigl(k-1-b+\alpha s^{(1-q)/2}k^{1-q}\bigr)
     -k(k+1)^{p-2}\right]\|x_k-x^*\|^2\\
&+\frac{cs^{1-p/2}}2\left(1+\alpha s^{(1-q)/2}k^{-q}
     -\frac{1+b}{k}\right)\|x_{k+1}\|^2 .
\end{aligned}
\end{equation}

\begin{lemma}\label{lem:discrete-descent}
Let $(x_k)$ be a sequence generated by Algorithm~\ref{alg:explicit}.
If $0<p\le2$, then for every fixed $b>0$ and all sufficiently large $k$,
\begin{align}
\E_{k+1}-\E_k
\le{}&-s\mu_k(F(x_k)-F^*)-\nu_k\|x_k-x_{k-1}\|^2\notag\\
&-\frac{cs^{1-p/2}}2
 \left(1+\alpha s^{(1-q)/2}k^{-q}-\frac{1+b}{k}\right)
 \|x_{k+1}-x_k\|^2\notag\\
&+\frac b2\Bigl(\alpha s^{(1-q)/2}\bigl(k^{p-q-1}-(k-1)^{p-q-1}\bigr)
 +(k-2-b)\bigl(k^{p-2}-(k-1)^{p-2}\bigr)\notag\\*
&\qquad\quad-k\bigl((k+1)^{p-2}-k^{p-2}\bigr)\Bigr)\|x_k-x^*\|^2\notag\\
&+\frac{cs^{1-p/2}}2
 \left(\alpha s^{(1-q)/2}\bigl(k^{-q}-(k-1)^{-q}\bigr)
 +\frac{1+b}{k(k-1)}\right)\|x_k\|^2\notag\\
&-\frac{bcs^{1-p/2}}{k}
 \langle x_{k+1},x_{k+1}-x^*\rangle ,\label{eq:discrete-descent}
\end{align}
where
\begin{align}
\mu_k={}&(k-1)^{p-2}\bigl(k-2+\alpha s^{(1-q)/2}(k-1)^{1-q}\bigr)^2
       -k^{p-2}\bigl(k-1+\alpha s^{(1-q)/2}k^{1-q}\bigr)^2\notag\\
       &+bk^{p-2}\bigl(k-1+\alpha s^{(1-q)/2}k^{1-q}\bigr),
       \label{eq:muk}\\
2\nu_k={}&(k-1)^{p-2}\bigl(k-2+\alpha s^{(1-q)/2}(k-1)^{1-q}\bigr)
       \bigl(k-2-b+\alpha s^{(1-q)/2}(k-1)^{1-q}\bigr)\notag\\
     &-(k-1)(k-1+b)k^{p-2}.\label{eq:nuk}
\end{align}
\end{lemma}
\begin{proof}
We estimate the two objective terms in $\E_{k+1}-\E_k$ by applying
the proximal-gradient inequality \eqref{eq:one-step-comparison} first at $x_k$ and then at $x^*$. The weights
in these two estimates are chosen so that the terms in
$\|x_{k+1}-x_k\|^2$ and $\|x_{k+1}-x^*\|^2$ cancel with those in the energy difference.
To see which weights are needed, expand the square in
\eqref{eq:discrete-energy} using
\[
2\langle x_{k+1}-x_k,x_k-x^*\rangle
=\|x_{k+1}-x^*\|^2-\|x_{k+1}-x_k\|^2-\|x_k-x^*\|^2 .
\]
The coefficient of $\|x_k-x^*\|^2$ is
$-bk(k+1)^{p-2}/2$ after adding the separate distance term in
\eqref{eq:discrete-energy} to the expansion.
Subtracting the same expansion at $k-1$ gives
\begin{equation}\label{eq:energy-difference-expanded}
\begin{aligned}
\E_{k+1}-\E_k
={}&sk^{p-2}\bigl(k-1+\alpha s^{(1-q)/2}k^{1-q}\bigr)^2(F(x_{k+1})-F^*)\\
&-s(k-1)^{p-2}\bigl(k-2+\alpha s^{(1-q)/2}(k-1)^{1-q}\bigr)^2(F(x_k)-F^*)\\
&+\frac{k^{p-2}}2\bigl(k-1+\alpha s^{(1-q)/2}k^{1-q}\bigr)\\
&\quad\times\Bigl[\bigl(k-1-b+\alpha s^{(1-q)/2}k^{1-q}\bigr)\|x_{k+1}-x_k\|^2
                   +b\|x_{k+1}-x^*\|^2\Bigr]\\
&-\frac{(k-1)^{p-2}}2\bigl(k-2+\alpha s^{(1-q)/2}(k-1)^{1-q}\bigr)\\
&\quad\times\Bigl[\bigl(k-2-b+\alpha s^{(1-q)/2}(k-1)^{1-q}\bigr)\|x_k-x_{k-1}\|^2
                   +b\|x_k-x^*\|^2\Bigr]\\
&-\frac b2 k(k+1)^{p-2}\|x_k-x^*\|^2
 +\frac b2(k-1)k^{p-2}\|x_{k-1}-x^*\|^2\\
&+\frac{cs^{1-p/2}}2\left(1+\alpha s^{(1-q)/2}k^{-q}-\frac{1+b}{k}\right)\|x_{k+1}\|^2\\
&-\frac{cs^{1-p/2}}2\left(1+\alpha s^{(1-q)/2}(k-1)^{-q}-\frac{1+b}{k-1}\right)\|x_k\|^2 .
\end{aligned}
\end{equation}

By the convexity of $f$, $f(\bar x_k)-f(y)\le
\langle\nabla f(\bar x_k),\bar x_k-y\rangle$ for any $y\in\Hh$.
Adding the upper bound on $f(x_{k+1})-f(\bar x_k)$ given by the $L$-Lipschitz continuity of $\nabla f$ yields
\[
f(x_{k+1})-f(y)\le\langle\nabla f(\bar x_k),x_{k+1}-y\rangle
                 +\frac L2\|x_{k+1}-\bar x_k\|^2.
\]
The optimality condition for the update \eqref{eq:update-equation} gives
\[
\bar x_k-x_{k+1}-s\nabla f(\bar x_k)
 -\frac{cs^{1-p/2}}{k^{p-1}(k-1+\alpha s^{(1-q)/2}k^{1-q})}x_{k+1}
\in s\partial g(x_{k+1}).
\]
By the convexity of $g$, for every $y\in\operatorname{dom}g$,
\begingroup
\medmuskip=3mu\thickmuskip=4mu
\[
s\bigl(g(x_{k+1})-g(y)\bigr)
\le\langle\bar x_k-x_{k+1}-s\nabla f(\bar x_k),x_{k+1}-y\rangle
-\frac{cs^{1-p/2}\langle x_{k+1},x_{k+1}-y\rangle}
{k^{p-1}(k-1+\alpha s^{(1-q)/2}k^{1-q})}.
\]
\endgroup
Multiplying the preceding estimate for $f(x_{k+1})-f(y)$ by $s$,
adding the estimate for $g$, and using
$2\langle\bar x_k-x_{k+1},x_{k+1}-y\rangle
=\|\bar x_k-y\|^2-\|x_{k+1}-y\|^2-\|\bar x_k-x_{k+1}\|^2$ yields
\begin{equation}\label{eq:one-step-comparison}
\begin{aligned}
2s(F(x_{k+1})-F(y))
\le{}&\|\bar x_k-y\|^2-\|x_{k+1}-y\|^2-(1-sL)\|x_{k+1}-\bar x_k\|^2\\
&-\frac{2cs^{1-p/2}\langle x_{k+1},x_{k+1}-y\rangle}
 {k^{p-1}(k-1+\alpha s^{(1-q)/2}k^{1-q})}.
\end{aligned}
\end{equation}
Take $k$ sufficiently large that $k-1-b+\alpha s^{(1-q)/2}k^{1-q}\ge0$.
Apply \eqref{eq:one-step-comparison} with $y=x_k$ and $y=x^*$,
multiply by $k-1-b+\alpha s^{(1-q)/2}k^{1-q}$ and $b$, respectively,
and add the two inequalities. Multiplying both sides of this sum by
$k^{p-2}(k-1+\alpha s^{(1-q)/2}k^{1-q})/2$ and using
the definition of $\mu_k$ in \eqref{eq:muk}, we obtain the identity for the left-hand side
\begin{equation}\label{eq:weighted-objective-differences}
\begin{aligned}[t]
&sk^{p-2}\bigl(k-1+\alpha s^{(1-q)/2}k^{1-q}\bigr)
 \Bigl[\bigl(k-1-b+\alpha s^{(1-q)/2}k^{1-q}\bigr)\\
&\qquad\quad\times(F(x_{k+1})-F(x_k))
 +b(F(x_{k+1})-F^*)\Bigr]\\
&\quad=sk^{p-2}\bigl(k-1+\alpha s^{(1-q)/2}k^{1-q}\bigr)^2(F(x_{k+1})-F^*)\\
&\qquad-s(k-1)^{p-2}\bigl(k-2+\alpha s^{(1-q)/2}(k-1)^{1-q}\bigr)^2(F(x_k)-F^*)\\
&\qquad+s\mu_k(F(x_k)-F^*).
\end{aligned}
\end{equation}
Subtracting $s\mu_k(F(x_k)-F^*)$ in
\eqref{eq:weighted-objective-differences} recovers the first two terms of
\eqref{eq:energy-difference-expanded}. Thus an upper bound for those two terms is the weighted right-hand side of
\eqref{eq:one-step-comparison} minus $s\mu_k(F(x_k)-F^*)$.
The weighted terms from $-\|x_{k+1}-y\|^2$
cancel the third term of \eqref{eq:energy-difference-expanded}.
The term in $\|x_{k+1}-\bar x_k\|^2$ is nonpositive since $s\le1/L$.
For the two terms from $\|\bar x_k-y\|^2$, write
$\|\bar x_k-x^*\|^2=\|\bar x_k-x_k\|^2+\|x_k-x^*\|^2
+2\langle\bar x_k-x_k,x_k-x^*\rangle$.
Substituting $\bar x_k-x_k=(k-1)(x_k-x_{k-1})/
(k-1+\alpha s^{(1-q)/2}k^{1-q})$ and using
$2\langle x_k-x_{k-1},x_k-x^*\rangle
=\|x_k-x^*\|^2-\|x_{k-1}-x^*\|^2+\|x_k-x_{k-1}\|^2$, we get
\begin{equation}\label{eq:extrapolated-distances}
\begin{aligned}[t]
&\bigl(k-1+\alpha s^{(1-q)/2}k^{1-q}\bigr)
 \Bigl[\bigl(k-1-b+\alpha s^{(1-q)/2}k^{1-q}\bigr)\|\bar x_k-x_k\|^2\\
&\qquad\quad+b\|\bar x_k-x^*\|^2\Bigr]\\
&\quad=(k-1)(k-1+b)\|x_k-x_{k-1}\|^2\\
&\qquad+b\bigl(2k-2+\alpha s^{(1-q)/2}k^{1-q}\bigr)\|x_k-x^*\|^2
 -b(k-1)\|x_{k-1}-x^*\|^2.
\end{aligned}
\end{equation}
After multiplication by $k^{p-2}/2$, the last term of
\eqref{eq:extrapolated-distances} cancels
$b(k-1)k^{p-2}\|x_{k-1}-x^*\|^2/2$ in
\eqref{eq:energy-difference-expanded}. Collecting the coefficients of $\|x_k-x_{k-1}\|^2$
in these two equations gives $-\nu_k$ by \eqref{eq:nuk}. The coefficient of
$\|x_k-x^*\|^2$ is $b/2$ times
\[
\begin{aligned}
&k^{p-2}\bigl(2k-2+\alpha s^{(1-q)/2}k^{1-q}\bigr)
 -(k-1)^{p-2}\bigl(k-2+\alpha s^{(1-q)/2}(k-1)^{1-q}\bigr)-k(k+1)^{p-2}\\
&\quad=\alpha s^{(1-q)/2}\bigl(k^{p-q-1}-(k-1)^{p-q-1}\bigr)
 +(k-2)\bigl(k^{p-2}-(k-1)^{p-2}\bigr)\\
&\qquad-k\bigl((k+1)^{p-2}-k^{p-2}\bigr).
\end{aligned}
\]
Since $p\le2$, we have $k^{p-2}-(k-1)^{p-2}\le0$. Thus replacing
$(k-2)(k^{p-2}-(k-1)^{p-2})$ by
$(k-2-b)(k^{p-2}-(k-1)^{p-2})$ gives the upper bound on the
coefficient of $\|x_k-x^*\|^2$ in \eqref{eq:discrete-descent}.
It remains to combine the weighted terms in
$\langle x_{k+1},x_{k+1}-y\rangle$ from \eqref{eq:one-step-comparison}
with the terms in $\|x_{k+1}\|^2$ and $\|x_k\|^2$ in
\eqref{eq:energy-difference-expanded}. At $y=x_k$ and $y=x^*$ the
weighted inner products sum to
\[
-\frac{cs^{1-p/2}}k\Bigl[
 \bigl(k-1-b+\alpha s^{(1-q)/2}k^{1-q}\bigr)
 \langle x_{k+1},x_{k+1}-x_k\rangle
 +b\langle x_{k+1},x_{k+1}-x^*\rangle\Bigr].
\]
Using $2\langle x_{k+1},x_{k+1}-x_k\rangle
=\|x_{k+1}\|^2-\|x_k\|^2+\|x_{k+1}-x_k\|^2$, the first inner product contributes
$-\frac{cs^{1-p/2}}{2}\left(1+\alpha s^{(1-q)/2}k^{-q}-\frac{1+b}{k}\right)$
to the coefficient of $\|x_{k+1}\|^2$, cancelling the corresponding term in
\eqref{eq:energy-difference-expanded}. Combining the remaining terms gives
\[
\begin{aligned}
&-\frac{cs^{1-p/2}}2\left(1+\alpha s^{(1-q)/2}k^{-q}-\frac{1+b}{k}\right)
  \|x_{k+1}-x_k\|^2-\frac{bcs^{1-p/2}}k\langle x_{k+1},x_{k+1}-x^*\rangle\\
&+\frac{cs^{1-p/2}}2\left(\alpha s^{(1-q)/2}\bigl(k^{-q}-(k-1)^{-q}\bigr)
                      +\frac{1+b}{k(k-1)}\right)\|x_k\|^2 .
\end{aligned}
\]
Inserting the three regularization terms above and the estimates from \eqref{eq:weighted-objective-differences} and \eqref{eq:extrapolated-distances} into \eqref{eq:energy-difference-expanded} gives
\eqref{eq:discrete-descent}.
This completes the proof.
\end{proof}

\Needspace*{4\baselineskip}
To use $-s\mu_k(F(x_k)-F^*)$ and $-\nu_k\|x_k-x_{k-1}\|^2$ in
\eqref{eq:discrete-descent}, we next bound $\mu_k$ and $\nu_k$ from below.

\begin{lemma}\label{lem:discrete-coefficients}
Suppose that $q$, $p$, and $\alpha$ satisfy one of the three conditions in
Theorem~\ref{thm:boundedness}. Choose $b>p(1+\alpha\sqrt{s})$ if $q=0$,
$b>p$ if $0<q<1$, and $p<b<\alpha-1$ if $q=1$. Let $\mu_k$ and
$\nu_k$ be given by \eqref{eq:muk} and \eqref{eq:nuk}, respectively.
Then there exist $m,n>0$ and an integer $K\ge2$ such that, for every $k\ge K$,
\begin{equation}\label{eq:discrete-positive}
\mu_k\ge m k^{p-1}\qquad\text{and}\qquad \nu_k\ge n k^{p-1}.
\end{equation}
\end{lemma}
\begin{proof}
To bound $\mu_k$, we apply the mean value theorem to
$t\mapsto t^{p-2}(t-1+\alpha s^{(1-q)/2}t^{1-q})^2$ on $[k-1,k]$.
By \eqref{eq:muk}, for some $\xi_k\in(k-1,k)$,
\begin{equation}\label{eq:mu-normalized-difference}
\begin{aligned}
\frac{\mu_k}{k^{p-1}}
={}& b\left(1-\frac1k+\alpha s^{(1-q)/2}k^{-q}\right)\\
&-\frac{1}{k^{p-1}}\left.\frac{d}{dt}
 \left[t^{p-2}\bigl(t-1+\alpha s^{(1-q)/2}t^{1-q}\bigr)^2\right]\right|_{t=\xi_k}.
\end{aligned}
\end{equation}
For $t>0$, direct differentiation gives
\begin{align*}
&\frac{1}{t^{p-1}}\frac{d}{dt}\left[t^{p-2}
              \bigl(t-1+\alpha s^{(1-q)/2}t^{1-q}\bigr)^2\right]\\
&\qquad=\left(1-\frac1t+\alpha s^{(1-q)/2}t^{-q}\right)
        \left(p+\frac{2-p}{t}+(p-2q)\alpha s^{(1-q)/2}t^{-q}\right).
\end{align*}
For $q>0$, the two factors tend to $1$ and $p$, respectively.
For $q=0$, they tend to $1+\alpha\sqrt{s}$ and
$p(1+\alpha\sqrt{s})$. Taking $t=\xi_k$ and using
$(\xi_k/k)^{p-1}\to1$ in \eqref{eq:mu-normalized-difference} gives
\[
\lim_{k\to\infty}\frac{\mu_k}{k^{p-1}}=
\begin{cases}
(1+\alpha\sqrt{s})\bigl(b-p(1+\alpha\sqrt{s})\bigr), & q=0,\\
b-p, & 0<q\le1.
\end{cases}
\]
By the choice of $b$, $\lim_{k\to\infty}\mu_k/k^{p-1}>0$.
Taking $m=\frac12\lim_{k\to\infty}\mu_k/k^{p-1}$ gives
$\mu_k\ge m k^{p-1}$ for all sufficiently large $k$.
For $q<1$, $\alpha s^{(1-q)/2}(k-1)^{1-q}\to+\infty$.
For $q=1$, this quantity equals $\alpha>1+b$.
Thus we may choose $\delta>0$ so that, for all sufficiently large $k$,
\[
 k-2+\alpha s^{(1-q)/2}(k-1)^{1-q}\ge k-1+b+\delta .
\]
The second factor in \eqref{eq:nuk} is therefore at least $k-1+\delta$.
Since $k^{p-2}\le(k-1)^{p-2}$, it follows that
\begin{align*}
 2\nu_k
 &\ge(k-1)^{p-2}\bigl[(k-1+b+\delta)(k-1+\delta)-(k-1)(k-1+b)\bigr]\\
 &=\delta(k-1)^{p-2}\bigl[2(k-1)+b+\delta\bigr]\ge2\delta(k-1)^{p-1}.
\end{align*}
Thus $\nu_k\ge\delta(k-1)^{p-1}\ge(\delta/2)k^{p-1}$ for all sufficiently
large $k$, since $((k-1)/k)^{p-1}\to1$. This gives \eqref{eq:discrete-positive}
with $n=\delta/2$. This completes the proof.
\end{proof}

\Needspace*{4\baselineskip}
We use the following comparison lemma to bound $\E_k$ and then to prove
that the shifted energy $\Eh_k$ tends to zero.

\begin{lemma}\label{lem:comparison-discrete}
Let $\eta>0$, and let $(H_k)$ and $(e_k)$ be real sequences.
Assume that $e_k\to0$ and that, for all sufficiently large $k$,
\begin{equation}\label{eq:discrete-comparison-recursion}
H_{k+1}\le\left(1-\frac\eta k\right)H_k+\frac{e_k}k.
\end{equation}
Then $\limsup_{k\to\infty}H_k\le0$.
If instead $e_k\le C$ for all sufficiently large $k$, then
$(H_k)$ is bounded above.
\end{lemma}
\begin{proof}
Let $\epsilon>0$. Choose an integer $K>\eta$ such that
\eqref{eq:discrete-comparison-recursion} holds and $e_k\le\epsilon$
for every $k\ge K$. Subtracting $\epsilon/\eta$ from both sides of
\eqref{eq:discrete-comparison-recursion} and iterating, using $0<1-\eta/k<1$, gives
\[
H_{n+1}-\frac\epsilon\eta
\le\left(H_K-\frac\epsilon\eta\right)
\prod_{k=K}^n\left(1-\frac\eta k\right).
\]
Using $1-\eta/k\le\exp(-\eta/k)$ for each $k\ge K$, we obtain
\[
0<\prod_{k=K}^n\left(1-\frac\eta k\right)
\le\exp\left(-\eta\sum_{k=K}^n\frac1k\right)\longrightarrow0.
\]
Thus $\limsup_{n\to\infty}H_n\le\epsilon/\eta$. Letting
$\epsilon\downarrow0$ gives $\limsup_{k\to\infty}H_k\le0$.

Finally, if $e_k\le C$ for $k\ge K>\eta$, \eqref{eq:discrete-comparison-recursion} gives,
by induction, $H_k\le\max\{H_K,C/\eta\}$ for $k\ge K$.
This completes the proof.
\end{proof}

We use \eqref{eq:discrete-descent} and Lemma~\ref{lem:comparison-discrete}
to bound $\E_k$. The definition \eqref{eq:discrete-energy} then gives
bounds for $F(x_k)-F^*$ and $\|x_k-x_{k-1}\|$.

\begin{theorem}\label{thm:discrete-bounded}
Let $(x_k)$ be a sequence generated by Algorithm~\ref{alg:explicit}.
Assume that $\nabla f$ is globally $L$-Lipschitz continuous, that
$c>0$ and $0<s\le 1/L$, and that $q$, $p$, and $\alpha$ satisfy one
of the three conditions in Theorem~\ref{thm:boundedness}.
Then $(x_k)$ is bounded and satisfies
\begin{equation}\label{eq:discrete-bigO}
F(x_k)-F^*=O(k^{-p}),\qquad
\|x_k-x_{k-1}\|=O(k^{-p/2}).
\end{equation}
For $b$ chosen as in Lemma~\ref{lem:discrete-coefficients}, the energy
sequence $(\E_k)$ is also bounded.
\end{theorem}
\begin{proof}
Choose $b$ as in Lemma~\ref{lem:discrete-coefficients}, so that
\eqref{eq:discrete-positive} holds. We first bound the coefficients of
$\|x_j-x^*\|^2$ and $\|x_{j+1}\|^2$ in the expression for $\E_{j+1}$
given by \eqref{eq:discrete-energy}. As in the proof
of Lemma~\ref{lem:discrete-coefficients},
$\alpha s^{(1-q)/2}j^{1-q}\ge1+b$ for all sufficiently large $j$.
Since $p\le2$, the mean value theorem gives
$0\le j^{p-2}-(j+1)^{p-2}\le(2-p)j^{p-3}$. It follows that
\begin{align*}
0&\le j^{p-2}\bigl(\alpha s^{(1-q)/2}j^{1-q}-1-b\bigr)
      +j\bigl(j^{p-2}-(j+1)^{p-2}\bigr)\\
 &\le\alpha s^{(1-q)/2}j^{p-q-1}+(2-p)j^{p-2}
 \le\alpha s^{(1-q)/2}+2-p,
\end{align*}
since $p-q-1\le0$ and $p-2\le0$. Thus the coefficient of
$\|x_j-x^*\|^2$ in \eqref{eq:discrete-energy} lies between $0$ and
$b(\alpha s^{(1-q)/2}+2-p)/2$. For the coefficient of $\|x_{j+1}\|^2$,
we use
$1\le 1+\alpha s^{(1-q)/2}j^{-q}-\frac{1+b}{j}
\le1+\alpha s^{(1-q)/2}$ for all sufficiently large $j$.
Thus $\E_{j+1}\ge0$, and the coefficient of $\|x_{j+1}\|^2$ is at least
$cs^{1-p/2}/2$.

We next estimate the coefficients of $\|x_k-x^*\|^2$ and $\|x_k\|^2$ in
\eqref{eq:discrete-descent}. For the coefficient of $\|x_k-x^*\|^2$,
we use $k^{p-q-1}\le(k-1)^{p-q-1}$, since $p\le q+1$.
Moreover, the convexity of $t\mapsto t^{p-2}$ gives
$k^{p-2}-(k-1)^{p-2}\le(k+1)^{p-2}-k^{p-2}$. Hence, for $k\ge2$,
\begin{subequations}\label{eq:coefficient-differences}
\begin{equation}\label{eq:distance-weight-bound}
\begin{aligned}
&\frac b2\Bigl[\alpha s^{(1-q)/2}\bigl(k^{p-q-1}-(k-1)^{p-q-1}\bigr)
 +(k-2-b)\bigl(k^{p-2}-(k-1)^{p-2}\bigr)\\
&\hspace{13mm} -k\bigl((k+1)^{p-2}-k^{p-2}\bigr)\Bigr]\\
&\qquad\le\frac{b(2+b)}2\bigl((k-1)^{p-2}-k^{p-2}\bigr)
 \le\frac{b(2+b)(2-p)}{2(k-1)^{3-p}} .
\end{aligned}
\end{equation}
For the coefficient of $\|x_k\|^2$, the inequality
$k^{-q}\le(k-1)^{-q}$ gives
\begin{equation}\label{eq:norm-weight-bound}
\frac{cs^{1-p/2}}2
 \left[\alpha s^{(1-q)/2}\bigl(k^{-q}-(k-1)^{-q}\bigr)+\frac{1+b}{k(k-1)}\right]
 \le\frac{cs^{1-p/2}(1+b)}{2k(k-1)} .
\end{equation}
\end{subequations}
For the last term in \eqref{eq:discrete-descent}, we use
\begin{align*}
 -2\langle x_{k+1},x_{k+1}-x^*\rangle
 &=-\|x_{k+1}-x^*\|^2-\|x_{k+1}\|^2+\|x^*\|^2\\
 &\le-\|x_{k+1}-x^*\|^2+\|x^*\|^2 .
\end{align*}
For the terms in $\|x_k-x^*\|^2$ and $\|x_k\|^2$ we use
\begin{align}
\|x_k-x^*\|^2&\le2\|x_{k+1}-x^*\|^2
+2\|x_{k+1}-x_k\|^2,\label{eq:discrete-current-distance-bound}\\
\|x_k\|^2&\le3\|x_{k+1}-x^*\|^2
+3\|x_{k+1}-x_k\|^2+3\|x^*\|^2.\notag
\end{align}
Substituting in \eqref{eq:discrete-descent} and using
\eqref{eq:distance-weight-bound} and \eqref{eq:norm-weight-bound},
we find that the terms in $\|x_k-x^*\|^2$ and $\|x_k\|^2$ contribute
at most
\begin{equation}\label{eq:discrete-absorption-weight}
\frac{b(2+b)(2-p)}{(k-1)^{3-p}}+\frac{3cs^{1-p/2}(1+b)}{2k(k-1)}
\end{equation}
to each of the coefficients multiplying $\|x_{k+1}-x^*\|^2$ and $\|x_{k+1}-x_k\|^2$.
The first fraction in \eqref{eq:discrete-absorption-weight} is $o(1/k)$
if $p<2$ and is zero if $p=2$. The second is $O(k^{-2})$.
Thus, for sufficiently large $k$, their sum is at most both
$bcs^{1-p/2}/(4k)$ and $cs^{1-p/2}/4$. Including these contributions,
the coefficients of $\|x_{k+1}-x^*\|^2$ and $\|x_{k+1}-x_k\|^2$ are
bounded above, respectively, by
\[
 -\frac{bcs^{1-p/2}}{2k}+\frac{bcs^{1-p/2}}{4k}
 =-\frac{bcs^{1-p/2}}{4k},\qquad
 -\frac{cs^{1-p/2}}{2}+\frac{cs^{1-p/2}}{4}
 =-\frac{cs^{1-p/2}}{4}.
\]
The coefficient of $\|x^*\|^2$ is $O(1/k)$.
Using \eqref{eq:discrete-positive} in \eqref{eq:discrete-descent} now gives
\begin{equation}\label{eq:discrete-bounded-descent}
\begin{aligned}
\E_{k+1}-\E_k\le{}&-ms k^{p-1}(F(x_k)-F^*)
-nk^{p-1}\|x_k-x_{k-1}\|^2\\
&-\frac{bcs^{1-p/2}}{4k}\|x_{k+1}-x^*\|^2
-\frac{cs^{1-p/2}}{4}\|x_{k+1}-x_k\|^2+\frac Ck.
\end{aligned}
\end{equation}
To bound $\E_k$ from above in \eqref{eq:discrete-energy}, we use the
bounds just obtained for the coefficients of $\|x_{k-1}-x^*\|^2$ and
$\|x_k\|^2$. For all sufficiently large $j$,
$\alpha s^{(1-q)/2}j^{1-q}\ge1+b$ and $j^{1-q}\le j$, so
\begin{equation}\label{eq:discrete-momentum-weight}
j^{p/2}\le j^{p/2-1}\bigl(j-1+\alpha s^{(1-q)/2}j^{1-q}\bigr)
\le (1+\alpha s^{(1-q)/2})j^{p/2}.
\end{equation}
Applying $\|u+v\|^2\le2\|u\|^2+2\|v\|^2$ to the square in $\E_k$ and
using \eqref{eq:discrete-momentum-weight} at $j=k-1$, we have
\begin{align*}
 &\frac{(k-1)^{p-2}}{2}
 \big\|\big(k-2+\alpha s^{(1-q)/2}(k-1)^{1-q}\big)(x_k-x_{k-1})
          +b(x_{k-1}-x^*)\big\|^2\\
 &\quad\le(1+\alpha s^{(1-q)/2})^2(k-1)^p\|x_k-x_{k-1}\|^2
              +b^2\|x_{k-1}-x^*\|^2 .
\end{align*}
Writing $x_{k-1}-x^*=(x_{k+1}-x^*)-(x_{k+1}-x_k)-(x_k-x_{k-1})$ gives
\begin{equation}\label{eq:discrete-previous-distance-bound}
 \|x_{k-1}-x^*\|^2\le3\bigl(\|x_{k+1}-x^*\|^2
                    +\|x_{k+1}-x_k\|^2+\|x_k-x_{k-1}\|^2\bigr).
\end{equation}
Substituting these two estimates and the bound for $\|x_k\|^2$ above
in \eqref{eq:discrete-energy} yields, for some $C_0>0$,
\begin{equation}\label{eq:discrete-energy-upper}
\begin{aligned}
0\le\E_k\le C_0\bigl(&sk^p(F(x_k)-F^*)
+k^p\|x_k-x_{k-1}\|^2\\
&+\|x_{k+1}-x^*\|^2+\|x_{k+1}-x_k\|^2
+\|x^*\|^2\bigr).
\end{aligned}
\end{equation}
Choose $\eta_0>0$ such that
$\eta_0 C_0<\min\{m,n,bcs^{1-p/2}/4,cs^{1-p/2}/4\}$.
Multiplying \eqref{eq:discrete-energy-upper} by $\eta_0/k$,
adding \eqref{eq:discrete-bounded-descent}, and using the choice of $\eta_0$
and $1/k\le1$, we obtain
\[
 \E_{k+1}\le(1-\eta_0/k)\E_k+C'/k,\qquad
 C'=C+\eta_0 C_0\|x^*\|^2 .
\]
Applying Lemma~\ref{lem:comparison-discrete} with $H_k=\E_k$,
$\eta=\eta_0$ and $e_k=C'$ gives an upper bound on $\E_k$.
Since $\E_k\ge0$ for all sufficiently large $k$, $(\E_k)$ is bounded.
By \eqref{eq:discrete-energy} and \eqref{eq:discrete-momentum-weight},
\[
\frac{cs^{1-p/2}}{2}\|x_k\|^2+s(k-1)^p(F(x_k)-F^*)\le\E_k
\]
for all sufficiently large $k$. Hence $(x_k)$ is bounded and
$F(x_k)-F^*=O(k^{-p})$. To estimate $\|x_k-x_{k-1}\|$, we apply
the triangle inequality to the squared norm involving $x_k-x_{k-1}$
in \eqref{eq:discrete-energy} at index $k-1$ and obtain
\begin{align*}
&(k-1)^{p/2-1}\bigl(k-2+\alpha s^{(1-q)/2}(k-1)^{1-q}\bigr)
\|x_k-x_{k-1}\|\\
&\qquad\le \sqrt{2\E_k}+b(k-1)^{p/2-1}\|x_{k-1}-x^*\|.
\end{align*}
Both $\sqrt{2\E_k}$ and $b(k-1)^{p/2-1}\|x_{k-1}-x^*\|$ are bounded since $\E_k$ and $x_{k-1}$ are bounded and $p\le2$. By \eqref{eq:discrete-momentum-weight} with $j=k-1$,
$(k-1)^{p/2}\|x_k-x_{k-1}\|$ is therefore bounded. Hence
$\|x_k-x_{k-1}\|=O(k^{-p/2})$, as asserted in \eqref{eq:discrete-bigO}.
This completes the proof.
\end{proof}

By Theorem~\ref{thm:discrete-bounded}, $(x_k)$ is bounded and
$F(x_k)\to F^*$. Thus every weak cluster point of $(x_k)$ belongs to
$S$. Using $x^*=P_S(0)$, we next prove that $x_k\to x^*$ and
sharpen the estimates for $F(x_k)-F^*$ and $\|x_k-x_{k-1}\|$
in \eqref{eq:discrete-bigO}.

\begin{theorem}\label{thm:discrete}
Let $(x_k)$ be a sequence generated by Algorithm~\ref{alg:explicit}
and let $x^*=P_S(0)$. Assume that $\nabla f$ is globally
$L$-Lipschitz continuous, $c>0$, $0<s\le 1/L$, and
$q$, $p$, and $\alpha$ satisfy one of the three conditions in Theorem~\ref{thm:boundedness}. Then
\begin{equation}\label{eq:discrete-littleo}
x_k\to x^*,\qquad F(x_k)-F^*=o(k^{-p}),\qquad
\|x_k-x_{k-1}\|=o(k^{-p/2}).
\end{equation}
\end{theorem}
\begin{proof}
By Theorem~\ref{thm:discrete-bounded}, $(x_k)$ is bounded
and $F(x_k)\to F^*$. We will use the projection property of $x^*$ to
control the inner product in the shifted energy. Once this energy tends
to zero, its squared-distance term will give convergence in norm.
We first show that
\begin{equation}\label{eq:discrete-projection}
\liminf_{k\to\infty}\langle x^*,x_k-x^*\rangle\ge0.
\end{equation}
If \eqref{eq:discrete-projection} failed, there would exist $\epsilon>0$ and a
subsequence $(x_{k_j})$ with $\langle x^*,x_{k_j}-x^*\rangle\le-\epsilon$
for every $j$. By boundedness, we may pass to a further subsequence such
that $x_{k_j}\rightharpoonup\bar x$. Since $F(x_{k_j})\to F^*$, weak lower
semicontinuity gives $\bar x\in S$. The characterization of $x^*=P_S(0)$ then yields
\[
0\le\langle x^*,\bar x-x^*\rangle
=\lim_{j\to\infty}\langle x^*,x_{k_j}-x^*\rangle
\le-\epsilon.
\]
This contradiction proves \eqref{eq:discrete-projection}.

Choose $b$ as in Lemma~\ref{lem:discrete-coefficients}. To see which
constant to subtract from $\E_k$, take the limit of the coefficient
of $\|x_k\|^2$ in \eqref{eq:discrete-energy} at index $k-1$:
\[
 \lim_{k\to\infty}\frac{cs^{1-p/2}}2
 \left(1+\alpha s^{(1-q)/2}(k-1)^{-q}-\frac{1+b}{k-1}\right)
 =\begin{cases}
    cs^{1-p/2}(1+\alpha\sqrt{s})/2,& q=0,\\
    cs^{1-p/2}/2,&q>0 .
  \end{cases}
\]
Denote this limit by $d/2$ and set $\Eh_k=\E_k-d\|x^*\|^2/2$.
Adding and subtracting $d\|x_k\|^2/2$ and expanding
$\|x_k\|^2-\|x^*\|^2=\|x_k-x^*\|^2+2\langle x^*,x_k-x^*\rangle$
gives
\begin{equation}\label{eq:discrete-shift}
\begin{aligned}
&\frac{cs^{1-p/2}}2\left(1+\alpha s^{(1-q)/2}(k-1)^{-q}
       -\frac{1+b}{k-1}\right)\|x_k\|^2-\frac d2\|x^*\|^2\\
&\quad=\frac d2\|x_k-x^*\|^2+d\langle x^*,x_k-x^*\rangle\\
&\qquad+\frac12\left[cs^{1-p/2}\left(1+\alpha s^{(1-q)/2}(k-1)^{-q}
       -\frac{1+b}{k-1}\right)-d\right]\|x_k\|^2 .
\end{aligned}
\end{equation}
The bracket in the last term of \eqref{eq:discrete-shift} tends
to zero by the preceding limit. Since $(x_k)$ is bounded, this term is
$o(1)$. The other three terms in \eqref{eq:discrete-energy} are
nonnegative for large $k$. Thus \eqref{eq:discrete-shift} and
\eqref{eq:discrete-projection} give
\[
 \liminf_{k\to\infty}\Eh_k
 \ge d\liminf_{k\to\infty}\langle x^*,x_k-x^*\rangle\ge0.
\]

For the upper bound, estimate the first three terms of $\E_k$ as in
the proof of \eqref{eq:discrete-energy-upper}, leaving the term in
$\|x_k\|^2$ in the form \eqref{eq:discrete-shift}. This yields,
for some $C_1>0$,
\begin{align*}
 \Eh_k\le{}&C_1\bigl(sk^p(F(x_k)-F^*)+k^p\|x_k-x_{k-1}\|^2
                 +\|x_{k-1}-x^*\|^2\bigr)\\
 &+\tfrac d2\|x_k-x^*\|^2+d\langle x^*,x_k-x^*\rangle+o(1).
\end{align*}
The descent estimate \eqref{eq:discrete-descent} involves $x_{k+1}-x^*$.
To compare terms at the same index, we use
\eqref{eq:discrete-previous-distance-bound} and
\eqref{eq:discrete-current-distance-bound}.
Also, $\langle x^*,x_k-x^*\rangle
=\langle x^*,x_{k+1}-x^*\rangle-\langle x^*,x_{k+1}-x_k\rangle$,
where $|\langle x^*,x_{k+1}-x_k\rangle|
\le\|x^*\|\|x_{k+1}-x_k\|\to0$ by \eqref{eq:discrete-bigO}.
Using $k^p\ge1$ and enlarging $C_1$ if needed, we obtain, for every
$\epsilon>0$ and all sufficiently large $k$,
\begin{equation}\label{eq:discrete-shift-upper}
\begin{aligned}
\Eh_k\le{}&C_1\bigl(sk^p(F(x_k)-F^*)+k^p\|x_k-x_{k-1}\|^2\\
&\qquad+\|x_{k+1}-x^*\|^2+\|x_{k+1}-x_k\|^2\bigr)
+d\langle x^*,x_{k+1}-x^*\rangle+\epsilon .
\end{aligned}
\end{equation}

Since $\Eh_{k+1}-\Eh_k=\E_{k+1}-\E_k$, we multiply
\eqref{eq:discrete-descent} by $k$. By \eqref{eq:coefficient-differences},
the sum of the two terms involving $\|x_k-x^*\|^2$ and $\|x_k\|^2$
in the resulting inequality is bounded above by
$\frac{b(2+b)(2-p)}2\,k(k-1)^{p-3}\|x_k-x^*\|^2
+\frac{cs^{1-p/2}(1+b)}{2(k-1)}\|x_k\|^2$.
Since $(x_k)$ is bounded, $1/(k-1)\to0$, and $(2-p)k(k-1)^{p-3}\to0$,
both contributions tend to zero in this upper bound. Here $(2-p)k(k-1)^{p-3}=0$ for $p=2$.
Using \eqref{eq:discrete-positive} and writing
$\langle x_{k+1},x_{k+1}-x^*\rangle
=\|x_{k+1}-x^*\|^2+\langle x^*,x_{k+1}-x^*\rangle$,
we obtain, for all sufficiently large $k$,
\begin{equation}\label{eq:shifted-discrete-descent}
\begin{aligned}
k(\Eh_{k+1}-\Eh_k)\le{}&
-msk^p(F(x_k)-F^*)-nk^p\|x_k-x_{k-1}\|^2
-\frac{kcs^{1-p/2}}2\|x_{k+1}-x_k\|^2\\
&-bcs^{1-p/2}\|x_{k+1}-x^*\|^2
-bcs^{1-p/2}\langle x^*,x_{k+1}-x^*\rangle+\epsilon .
\end{aligned}
\end{equation}
Choose $\eta>0$ such that $\eta C_1<\min\{m,n,cs^{1-p/2}/2,bcs^{1-p/2}\}$
and $\eta d<bcs^{1-p/2}$. Adding $\eta$ times \eqref{eq:discrete-shift-upper}
to \eqref{eq:shifted-discrete-descent} gives
\[
k(\Eh_{k+1}-\Eh_k)+\eta\Eh_k
\le-(bcs^{1-p/2}-\eta d)\langle x^*,x_{k+1}-x^*\rangle+(1+\eta)\epsilon .
\]
Fix $\epsilon>0$. To apply Lemma~\ref{lem:comparison-discrete}, we
first move the constant $(1+\eta)\epsilon$ into the left-hand side.
Dividing by $k$ and subtracting $(1+\eta)\epsilon/\eta$ from both sides
of the resulting bound on $\Eh_{k+1}$ gives
\[
 \Eh_{k+1}-\frac{(1+\eta)\epsilon}{\eta}
 \le\left(1-\frac{\eta}{k}\right)
       \left(\Eh_k-\frac{(1+\eta)\epsilon}{\eta}\right)
 +\frac{bcs^{1-p/2}-\eta d}{k}
       [-\langle x^*,x_{k+1}-x^*\rangle]_+ .
\]
Here $bcs^{1-p/2}-\eta d>0$, and the positive part tends to zero by
\eqref{eq:discrete-projection}. The lemma now gives
$\limsup_{k\to\infty}\Eh_k\le(1+\eta)\epsilon/\eta$.
Letting $\epsilon\downarrow0$ and using the lower bound on
$\liminf_{k\to\infty}\Eh_k$, we conclude that $\Eh_k\to0$.
To conclude, use \eqref{eq:discrete-energy} at index $k-1$ and
\eqref{eq:discrete-shift}. For large $k$ the coefficient of $\|x_{k-1}-x^*\|^2$ in $\E_k$ is
nonnegative. Discard this term and bound the absolute value of the
last term in \eqref{eq:discrete-shift} by $\epsilon$.
Thus, by \eqref{eq:discrete-momentum-weight}, for every $\epsilon>0$ and
all sufficiently large $k$,
\begin{equation}\label{eq:discrete-selected-terms}
\begin{aligned}
0\le{}&s(k-1)^p(F(x_k)-F^*)+\frac d2\|x_k-x^*\|^2\\
&+\frac{(k-1)^{p-2}}2\left\|\bigl(k-2+\alpha s^{(1-q)/2}(k-1)^{1-q}\bigr)
(x_k-x_{k-1})+b(x_{k-1}-x^*)\right\|^2\\
\le{}&\Eh_k-d\langle x^*,x_k-x^*\rangle+\epsilon .
\end{aligned}
\end{equation}
Since $\Eh_k\to0$ and \eqref{eq:discrete-projection} holds, taking the
upper limit in \eqref{eq:discrete-selected-terms} and letting
$\epsilon\downarrow0$ gives $\|x_k-x^*\|\to0$ and $k^p(F(x_k)-F^*)\to0$.
The third nonnegative term on the left of \eqref{eq:discrete-selected-terms}
also tends to zero. Taking its square root and using the triangle
inequality together with $b(k-1)^{p/2-1}\|x_{k-1}-x^*\|\to0$, we obtain
\[
(k-1)^{p/2-1}\bigl(k-2+\alpha s^{(1-q)/2}(k-1)^{1-q}\bigr)
\|x_k-x_{k-1}\|\to0 .
\]
The lower bound in \eqref{eq:discrete-momentum-weight} gives
$k^{p/2}\|x_k-x_{k-1}\|\to0$, completing the proof.
\end{proof}

The following parameter choice illustrates the agreement between the
continuous and discrete rates when $q=1$ and $p=2$.

\begin{remark}
\label{rem:explicit-parameters}
Take $g=0$, $q=1$, $p=2$, $\alpha=4$, $c>0$, and $0<s\le 1/L$.
The choice $b=5/2$ lies in $(2,3)$, as required for the continuous
estimate in Theorem~\ref{thm:boundedness} and the discrete estimate in
Lemma~\ref{lem:discrete-coefficients}. Theorems~\ref{thm:continuous} and~\ref{thm:discrete} therefore give
$x(t)\to x^*$ and $x_k\to x^*$, together with
\[
f(x(t))-f^*=o(t^{-2}),\quad \|\dot x(t)\|=o(t^{-1}),\qquad
f(x_k)-f^*=o(k^{-2}),\quad \|x_k-x_{k-1}\|=o(k^{-1}).
\]
The constant $b$ is used in the energy estimates, while the algorithm
requires only $\alpha$, $c$, $p$, $q$, and $s$.
\end{remark}

When $q=1$ and $p=2$, Lemma~\ref{lem:discrete-coefficients} requires
$2<b<\alpha-1$. At $\alpha=3$ the interval $(2,\alpha-1)$ is empty. We take $b=2$
in \eqref{eq:discrete-descent} to estimate $F(x_k)-F^*$,
$\|x_k-x_{k-1}\|$, and the logarithmic average of $\|x_{k+1}-x^*\|^2$.

\begin{theorem}\label{thm:discrete-critical}
Let $(x_k)$ be a sequence generated by Algorithm~\ref{alg:explicit}
and let $x^*=P_S(0)$. Assume that $\nabla f$ is globally
$L$-Lipschitz continuous, $0<s\le 1/L$, $q=1$, $p=2$,
$\alpha=3$, and $c>0$. Then
\begin{equation*}
F(x_k)-F^*=o(\log k/k^2),\qquad
\|x_k-x_{k-1}\|=o(\sqrt{\log k}/k).
\end{equation*}
For every fixed $K\ge2$,
\begin{equation}\label{eq:discrete-critical-average}
\frac1{\log n}\sum_{k=K}^n\frac{\|x_{k+1}-x^*\|^2}{k}\to0,
\qquad \liminf_{k\to\infty}\|x_k-x^*\|=0.
\end{equation}
\end{theorem}
\begin{proof}
Take $b=2$. Substituting $q=1$, $p=2$, and $\alpha=3$ in
\eqref{eq:discrete-energy} at index $k-1$, we obtain
\begin{equation}\label{eq:discrete-critical-energy}
\E_k=s(k+1)^2(F(x_k)-F^*)+\frac12\|(k+1)(x_k-x_{k-1})
+2(x_{k-1}-x^*)\|^2+\frac c2\|x_k\|^2.
\end{equation}
With these parameters, \eqref{eq:muk} and \eqref{eq:nuk}
give $\mu_k=1$ and $\nu_k=0$, while the coefficients of
$\|x_k-x^*\|^2$ and $\|x_k\|^2$ in \eqref{eq:discrete-descent} vanish.
Using
$2\langle x_{k+1},x_{k+1}-x^*\rangle
=\|x_{k+1}-x^*\|^2+\|x_{k+1}\|^2-\|x^*\|^2$ for the
inner product gives
\begin{equation}\label{eq:discrete-critical-descent}
\begin{aligned}
\E_{k+1}-\E_k\le{}&-s(F(x_k)-F^*)
-\frac c2\|x_{k+1}-x_k\|^2\\
&-\frac ck\bigl(\|x_{k+1}-x^*\|^2
+\|x_{k+1}\|^2-\|x^*\|^2\bigr).
\end{aligned}
\end{equation}
Choose $K\ge2$ sufficiently large for \eqref{eq:discrete-critical-descent}
to hold. The choice of $K$ does not affect the limit in
\eqref{eq:discrete-critical-average}, since changing finitely many
summands changes the normalized sum by $O(1/\log n)$.
Dropping the nonpositive terms in \eqref{eq:discrete-critical-descent}
and summing gives
\[
 0\le\E_k\le\E_K+c\|x^*\|^2\sum_{j=K}^{k-1}1/j=O(\log k).
\]
The inequality $s(k+1)^2(F(x_k)-F^*)\le\E_k$
implies $F(x_k)\to F^*$. We next show that
\[
[\|x^*\|^2-\|x_k\|^2]_+\to0.
\]
Otherwise, there would exist $\epsilon>0$ and a subsequence
$(x_{k_j})$ such that $\|x_{k_j}\|^2\le\|x^*\|^2-\epsilon$.
This subsequence is bounded. Passing to a further subsequence,
we may assume that $x_{k_j}\rightharpoonup\bar x$.
By the weak lower semicontinuity of $F$ and the fact that $F(x_k)\to F^*$,
\[
F^*\le F(\bar x)\le\liminf_{j\to\infty}F(x_{k_j})=F^*,
\]
so $\bar x\in S$. By the minimum-norm property of $x^*$ and the weak lower
semicontinuity of the norm, we have
\[
\|x^*\|^2\le\|\bar x\|^2
\le\liminf_{j\to\infty}\|x_{k_j}\|^2
\le\|x^*\|^2-\epsilon,
\]
a contradiction. For every $\epsilon>0$, we may therefore choose
$N\ge K$ such that $[\|x^*\|^2-\|x_{k+1}\|^2]_+\le\epsilon$ for all
$k\ge N$. The sum up to $N-1$ is constant, and the sum from $N$ to $n$ is at most $\epsilon\sum_{k=N}^n 1/k$. Dividing by $\log n$ and then letting $n\to\infty$ and $\epsilon\downarrow0$, we get $\sum_{k=K}^n [\|x^*\|^2-\|x_{k+1}\|^2]_+/k=o(\log n)$.
Summing \eqref{eq:discrete-critical-descent} from $K$ to $n$ yields
\[
0\le\E_{n+1}+c\sum_{k=K}^n
\frac{\|x_{k+1}-x^*\|^2}{k}
\le\E_K+c\sum_{k=K}^n
\frac{[\|x^*\|^2-\|x_{k+1}\|^2]_+}{k}
=o(\log n).
\]
Dividing by $\log n$ gives the limit of the sum in \eqref{eq:discrete-critical-average}
and $\E_{n+1}/\log n\to0$. Using \eqref{eq:discrete-critical-energy}, we obtain
\[
\|(k+1)(x_k-x_{k-1})+2(x_{k-1}-x^*)\|
=o(\sqrt{\log k}),\qquad
\|x_k\|=o(\sqrt{\log k}).
\]
The triangle inequality then gives $\|x_k-x_{k-1}\|=o(\sqrt{\log k}/k)$,
and $s(k+1)^2(F(x_k)-F^*)\le\E_k$ gives $F(x_k)-F^*=o(\log k/k^2)$.
Finally, if $\|x_k-x^*\|\ge\epsilon>0$ for every sufficiently large $k$,
then $(\log n)^{-1}\sum_{k=K}^n 1/k\to1$ would imply
$\liminf_{n\to\infty}(\log n)^{-1}\sum_{k=K}^n\|x_{k+1}-x^*\|^2/k
\ge\epsilon^2$, contrary to the first limit in \eqref{eq:discrete-critical-average}, already proved above. This proves $\liminf_{k\to\infty}\|x_k-x^*\|=0$.
This completes the proof.
\end{proof}

\section{Conclusion}\label{sec:conclusion}
For every $\alpha>3$ and $c>0$, we have answered the critical strong-convergence
\textbf{open question} stated by Attouch et al.~\cite{Attouch2022}
and by Attouch and L\'aszl\'o~\cite[Remark~4]{AttouchLaszlo2024}
for the dynamical system \eqref{eq:critical-model}.
The whole trajectory converges
strongly to $x^*$ in a real Hilbert space without an eventual ball condition,
with $f(x(t))-f^*=o(t^{-2})$.
On the critical line $p=q+1$ with $0<q<1$, we have also answered the question
left open by L\'aszl\'o~\cite{Laszlo2023} by proving strong convergence of every trajectory
to $x^*$ without an eventual ball condition and sharpening both
the objective and velocity rates.
When $\nabla f$ is globally Lipschitz continuous, the corresponding
proximal-gradient algorithm for $F=f+g$ selects the minimum-norm minimizer
of $F$ in all three parameter ranges of Theorem~\ref{thm:continuous},
with $F(x_k)-\min F=o(k^{-p})$.
For $q=1$, $p=2$, and $\alpha=3$, we obtain logarithmically corrected
objective rates and strong convergence along subsequences to the respective
minimum-norm solutions in continuous and discrete time.

\bmhead{Funding}
This work was funded by the National Natural Science Foundation of China~(Grant Nos.~12571318 and~12601606) and the Sichuan Science and Technology Program~(Grant No.~2025ZNSFSC0813).

\begingroup
\interlinepenalty=10000
\Needspace{6\baselineskip}
\addtolength{\bibsep}{0pt plus 2pt}

\endgroup
\end{document}